\documentclass[letterpaper, journal]{IEEEtran}
\usepackage{myPackages}

\usepackage[caption=false,font=normalsize,labelfont=sf,textfont=sf]{subfig}
\usepackage{textcomp}
\usepackage{stfloats}
\usepackage{url}
\usepackage{verbatim}

\begin{document}

\title{\vspace{-1cm}Observer Design and Sensor Placement Objectives for Optimal Thermal Deformation Estimation in Lithography}
\IEEEspecialpapernotice{\small\textcopyright 2026 IEEE. This work is under review at IEEE Transactions on Control Systems Technology. Personal use of this material is permitted. Permission from IEEE must be obtained for all other uses, in any current or future media, including reprinting/republishing this material for advertising or promotional purposes, creating new collective works, for resale or redistribution to servers or lists, or reuse of any copyrighted component of this work in other works.\vspace{-.6cm}}
 
\author{Rapha\"el Goetz, Bardia Sharif, Nathan van de Wouw, \IEEEmembership{Fellow, IEEE}, Tom Oomen, \IEEEmembership{Senior Member, IEEE},\\ Marc van de Wal, Hans Zwart
\thanks{R. Goetz, H. Zwart, N. van de Wouw and T. Oomen are with the Department of Mechanical Engineering, Eindhoven University of Technology, 5600 MB Eindhoven, The Netherlands (e-mail: r.p.p.f.goetz@tue.nl, h.j.zwart@tue.nl, n.v.d.wouw@tue.nl, t.a.e.oomen@tue.nl). \textit{Corresponding author: R. Goetz}}
\thanks{H. Zwart is also with the Department of Applied Mathematics, University of Twente, 7500 AE Enschede, The Netherlands.}
\thanks{B. Sharif and M. van de Wal are with ASML, 5504 DR Veldhoven, The Netherlands, (e-mail: marc.van.de.wal@asml.com, bardia.sharif@asml.com).}
} 
 

\maketitle
\vspace{-.5cm}
\begin{abstract}
    Accurate estimation of unmeasurable variables is essential for high-precision control of lithographic systems. This problem also arises in compensating for thermal deformation in high-precision mechatronics. This paper proposes an approach for the optimal design of both the sensor locations and the observer to efficiently maximize the short-term output estimation performance for stochastic discrete-time linear time-invariant (LTI) systems. The proposed approach first introduces a computationally efficient optimal observer that is computationally faster than the Kalman filter for short estimation horizons and high-dimensional systems. Next, several surrogate sensor placement objectives for the short-term output estimation performance are investigated: the trace of the infinite-horizon estimation error covariance, the logarithm of the determinant ($\log\det$) of a lifted covariance and the trace of a modified finite- and infinite-horizon observability Gramian. A single sensor is placed according to these different sensor placement surrogates, and its estimation performance is evaluated on a 3D thermoelastic model for high-precision lithography. Overall, this work provides and compares design frameworks for concurrent sensor placement and observer design in high-precision lithography applications.
\end{abstract}


\section{INTRODUCTION}

Accurate estimation for control and diagnostics of dynamical systems strongly depends on sensor placement and observer design. Since control laws and diagnostic methods typically rely on estimated variables computed by an observer exploiting sensor measurements, both the sensor configuration and observer design play a critical role in the overall system performance. This co-design problem arises in diverse applications including efficient thermal control, structural health monitoring, efficient operation of chemical processes, and vibration reduction in flexible structures
\cite{gupta_optimization_2010}, \cite{zaniniCombinedSensorPlacement2013}, \cite{wrobelOptimalSensorPlacement2023}.

\begin{figure}[!b]
    \centering
    \includegraphics[width = .95\columnwidth]{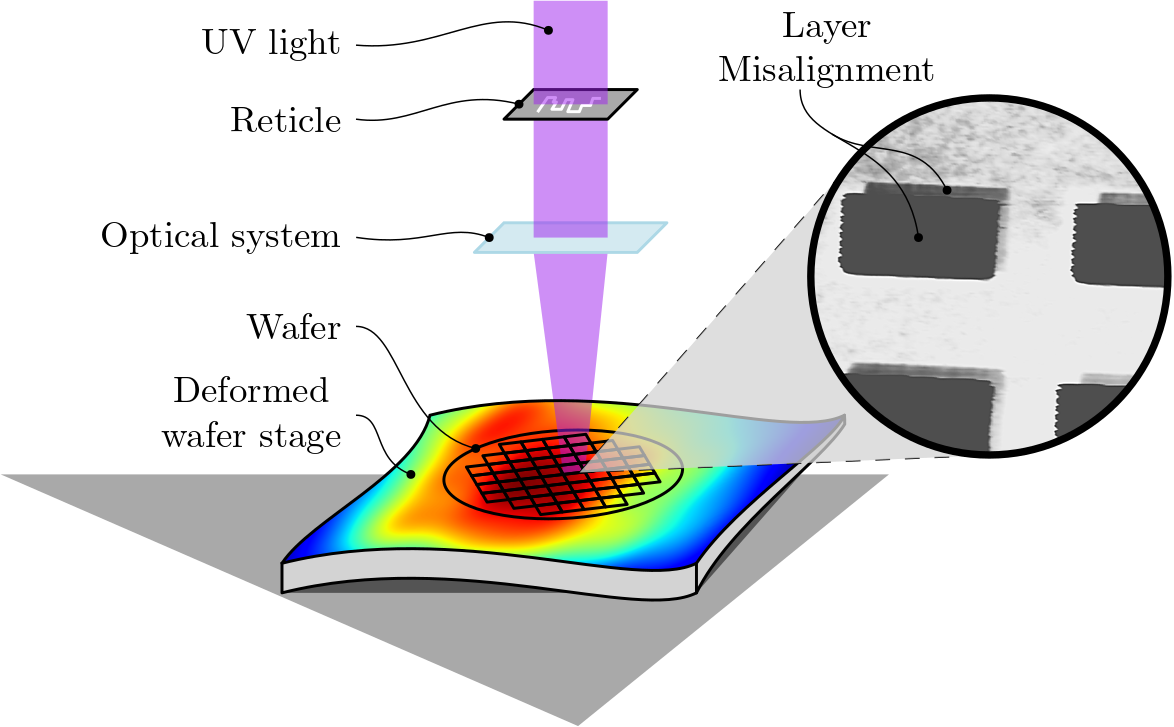}
    \caption{Because of heat generated by the UV light, the motion actuators and the motion table, the wafer stage deforms causing layer misalignment.}
    \label{fig_SP_Context}
\end{figure}

The application considered in this work, where sensor placement and observer design also play a decisive role, is the accurate thermal deformation estimation of the wafer stage in high-precision lithography machines. Lithography is a key technology driving the semiconductor industry as it determines the feature size of microchips. The smaller the feature size is, the more transistors a microchip can contain, thereby reducing cost, boosting performance, improving energy efficiency and ultimately unlocking future technological innovations. The lithography machines use ultraviolet (UV) light to print electronic patterns on a silicon disk called the wafer. Several electronic layers must be printed on top of each other for manufacturing a chip. Accurate alignment between those printed layers is required which typically needs nanometer positioning precision \cite{butler_position_2011}, \cite{heertjes_control_2020}. This required precision is hindered by the thermal deformation of the stage holding the wafer and positioning it for exact exposure. Positioning inaccuracy leads to layer misalignment and ultimately to malfunctioning chips (see Figure \ref{fig_SP_Context}). Knowledge of these thermal deformations is essential to their compensation. However, they are not directly measurable and must therefore be estimated from temperature measurements. The goal is to find both the sensor layout and observer that maximize the estimation accuracy of the heat-induced displacement at specific locations on the wafer stage.

The thermoelastic dynamics of this lithography application can be modeled by a stochastic discrete linear-time-invariant (LTI) system, for which solving the sensor placement and observer design problem is challenging. Regarding the observer design problem, a state estimator is often used for this class of systems. However, when only few outputs must be estimated instead of the full state, this approach might be computationally inefficient. For the sensor placement problem, maximizing the estimation accuracy for stochastic systems boils down to minimizing the trace of the estimation error covariance. This sensor placement problem is known to be NP-hard \cite{zhang_sensor_2017}. Another obstacle is the combinatorial growth of the feasible set of sensor layouts with the problem dimension and the number of sensors to be placed, making exhaustive search impractical. These three challenges raise the question of how to co-design the observer and the sensor locations in a way that maximizes the estimation accuracy while keeping the optimization process computationally feasible.


Instead of solving directly the NP-hard sensor placement problem, several surrogate objectives could be used, see \cite{gupta_optimization_2010}, \cite{van_de_wal_review_2001} or \cite{kubruslySensorsControllersLocation1985} for a broad overview of sensor placement in different contexts. A common approach for sensor placement is to use observability properties as optimization metric. In \cite{zaniniCombinedSensorPlacement2013}, sensors are placed sequentially until the observability matrix is full rank. The observability Gramian is also used to quantify how observable a mode is. In \cite{wrobelOptimalSensorPlacement2023} and \cite{summersSubmodularityControllabilityComplex2016}, many Gramian-based functions are optimized: the logarithm of the determinant ($\log\det$), the trace of the inverse, the minimum eigenvalue, the rank and the determinant. Advantages of the observability Gramian include its cheap computation and its modularity property, allowing to solve the optimization problem in polynomial time. However, even if observability is a natural condition for good estimation, sensor placement criteria based observability Gramians do not necessarily guarantee optimal estimation performance as shown in \cite{morrisComparisonActuatorPlacement2015} for the dual problem, i.e., actuator placement. A second approach is to use the finite- and infinite-horizon estimation error covariance matrix \cite{Goetz_2025}. Whereas optimizing the trace of those covariances remains NP-hard \cite{zhang_sensor_2017} and lacks modularity properties \cite{jawaidSubmodularityGreedyAlgorithms2015}, \cite{tzoumasSensorPlacementOptimal2016}, the authors of \cite{jawaidSubmodularityGreedyAlgorithms2015} use the logarithm of the determinant ($\log \det$) of the covariance of a lifted vector consisting of the initial state and the disturbance sequence to obtain supermodularity, which guarantees a greedy algorithm to be near-optimal \cite{nemhauserAnalysisApproximationsMaximizing1978}. 

For the selection of the best surrogate sensor placement objective in terms of estimation accuracy and computational effort, the following objectives are compared in this paper:
\begin{itemize}
    \item the trace of the transient estimation error covariance,
    \item the trace of the steady-state estimation error covariance,
    \item the $\log\, \det$ of the estimation error covariance of the lifted vector of the initial state and disturbance sequence,
    \item the trace of modified transient and steady-state observability Gramians.
\end{itemize}

While co-designing the sensor layout and observer falls within the Kalman filter framework for linear stochastic systems, directly applying a Kalman filter is computationally expensive, even though optimal, as it estimates the entire state rather than few outputs of lower dimensions. Nevertheless, due to the strong state to output coupling (thermal to deformation coupling), the entire state is needed to reconstruct the outputs. For this reason, no reduced-order (functional) observers exist for this problem \cite{fernandoFunctionalObservabilityDesign2010}, \cite{darouachExistenceDesignFunctional2000}, \cite{mooreMinimalOrderObservers1975}. Another approach is to use other forms of the Kalman filter that are computationally more efficient such as the square-root form, the information filter, the Chandrasekhar filter \cite{verhaegenNumericalAspectsDifferent1986}. However, none of those approaches reduces the Kalman filter complexity of $\mathcal{O}(n^3)$ with $n$ the state dimension \cite{verhaegenNumericalAspectsDifferent1986}. In this work, we propose a functional observer design with lower computational complexity for finite-horizon estimation. 


This article presents three main contributions:
\begin{enumerate}
    \item The design of a computationally efficient optimal functional observer,
    \item The comparison of surrogate objectives for optimal sensor placement to propose the best alternative,
    \item The demonstration of the resulting sensor layout and observer co-design approach on the industrial case study of the wafer stage in high-precision lithography.
\end{enumerate}

The paper is structured as follows. In Section \ref{sec_ModProb_Descr}, the sensor placement and observer design problem is formulated and the 3D thermoelastic model for the case study is presented. The Section \ref{sec_out_obs} focuses on the first contribution, the derivation of the alternative optimal functional observer. In the same section, we directly show on our case study the efficiency of this observer. In Section \ref{sec_cost_fct}, surrogate sensor placement objectives are discussed, forming the theoretical basis for the second contribution. Finally, the results for single-sensor placement problems are presented in Section \ref{sec_res}. Section \ref{sec_conc} closes with concluding remarks.

\textit{Notations:} A symmetric matrix $A = A^\top \in\mathbb{R}^{n\times n}$ is called positive definite if $x^\top A x > 0$ for all $x\in\mathbb{R}^n\setminus{0}$, and is written as $A\succ 0$. Similarly, the matrix $A$ is positive semi-definite if $x^\top A x \geq 0$ for all $x\in\mathbb{R}^n$, and is written as $A\succeq 0$. Moreover, the inverse transpose is written $ A^{-\top} = A^{-1^\top} = A^{\top^{-1}}$. A Gaussian random variable $X$ with mean $\mu$ and variance matrix $\sigma$ is written as $X \sim \mathcal{N}(\mu,\sigma)$. The expected value of the random variable $X$ is denoted by $\mathbb{E}[X]$. The independence of the random variables $X$ and $Y$ is denoted by $X\ind Y$. The signal $\hat{X}_{s|t}$ denotes an estimate of $X_s$ at time $s$ using measurements until time $t$. The vector (spatial) differential operator is written $\nabla$. The Laplacian operator is denoted $\Delta = \nabla \cdot \nabla$.
\section{PROBLEM DESCRIPTION AND MODELLING}\label{sec_ModProb_Descr}
In Section \ref{ssec_Prob_form}, we formulate the sensor placement and observer design problem for the considered application and in Section \ref{ssec_3DMod}, we derive the associated thermoelastic model.

\subsection{Problem formulation}\label{ssec_Prob_form}

We now present the mathematical formulation of the goal stated in the introduction: \textit{to design the optimal sensor layout and observer that maximize the output estimation accuracy, especially for the estimation of the thermally induced displacement in high-precision mechatronic systems}. In this context, the following key aspects must be taken into account:
\begin{aspect}[Output estimation]\label{asp_out_est}
Rather than estimating the entire state (temperature field), only a linear map of the state must be estimated, specifically the heat-induced deformation at some locations, which, for the case study of Section \ref{sec_res}, are located at the four position sensors (encoder) locations.
\end{aspect}
\begin{aspect}[Few sensors, outputs and disturbances]\label{asp_sens}
The number of sensors, outputs and disturbances are in general significantly smaller than the state dimension, i.e., the temperature field.
\end{aspect}
\begin{aspect}[Short estimation interval]\label{asp_est_int}
Accurate deformation estimation is only necessary during the approximately 10-second exposure since it is partly measured prior to exposure.
\end{aspect}

\begin{figure}[b]
    \centering
    \includegraphics[width = 0.95\columnwidth]{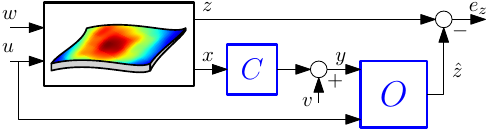}
    \caption{Block scheme of the system where the elements to design are in blue: the sensor layout $C$ and the observer $O$. The state $x$ is the temperature field, the output $z$ is the heat-induced deformation, $y$ contains the temperatures measured regarding layout $C$ and affected by a noise $v$, $u$ contains the heat loads and $w$ the heat disturbances.}
    \label{fig_Block_Scheme}
\end{figure}

The third aspect indicates that the short-term estimation performance must be maximized, which is equivalent to minimizing the (short-term) estimation error. The associated error metric, denoted by $\mathcal{E}$, is mathematically formulated as the average squared estimation error over a specified time interval,
\begin{equation}\label{eq_est_perf}
    \mathcal{E} := \frac{1}{k_f}\sum_{k=1}^{k_f}\mathbb{E}\left[\|e_{z_k}\|^2\right],
\end{equation}
where $k$ is the discrete time instant and $k_f$ is the final time index. In \eqref{eq_est_perf}, $e_z = z-\hat{z}$ is the output estimation error with $\hat{z}$ the estimate of the performance output $z$, computed by the observer $O$ based on temperature measurement $y$, related to the sensor layout $C$, see Figure \ref{fig_Block_Scheme}. The sensor and observer design problem can now be formulated as follows:
\begin{equation}\label{eq_gen_opt}
    [C^*,O^*] = \argmin_{C\in\Omega_C,O} \mathcal{E}(C,O)
\end{equation}
where $C^*$ is the best layout of $n_y$ sensors and $O^*$ the best observer design. The constraint $C\in\Omega_C$ indicates that the sensor can only be positioned at specific locations.

As shown in \cite{Goetz_2025}, the coupled minimization problem \eqref{eq_gen_opt} equals the nested minimization that can be solved sequentially,
\begin{equation}\label{eq_comp_criterion}
    \min_{C\in\Omega_C}\min_{O} \mathcal{E}(C,O).
\end{equation}

\subsection{Thermoelastic dynamics modelling of the wafer stage}\label{ssec_3DMod}
\begin{figure}[b] 
    \centering 
    \includegraphics[width = .82\columnwidth]{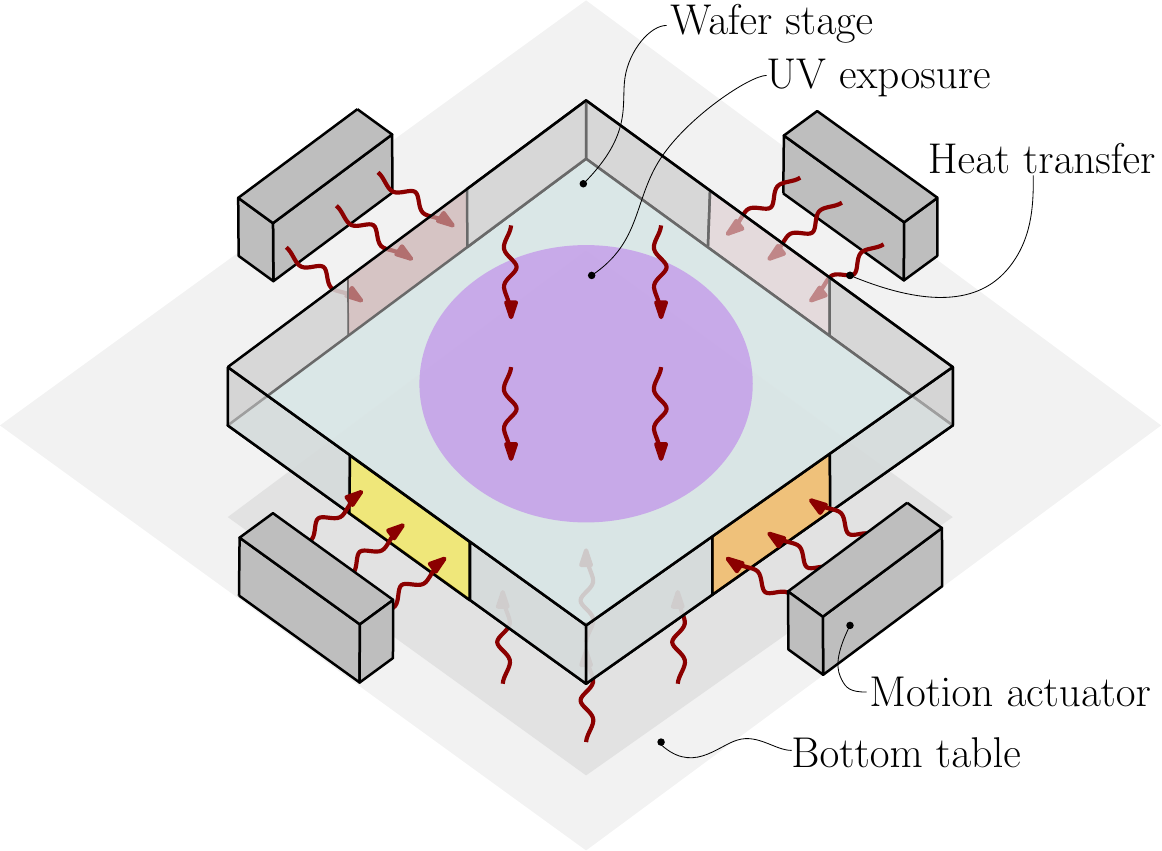}
    \caption{Illustration of the wafer stage with the heat transferred by the actuators, the UV light and the bottom table.}
    \label{fig_WS_cont}
\end{figure}

The component of lithography machines under study is the wafer stage. We model it as a $0.3\times 0.3\times 0.05$ meters box of stainless steel occupying a domain $\Xi=[-0.15,0.15]\times[-0.15,0.15]\times[-0.025,0.025]\subset\R^3$ with the following material properties: density $\rho = 7850\ \mathrm{kg/m^3}$, heat capacity $c_p = 450\ \mathrm{J/kg\,K}$, thermal conductivity $\kappa = 45\ \mathrm{W/K\,m}$, coefficient of thermal expansion $\alpha = 11\cdot 10^{-6}\ \mathrm{K^{-1}}$ at $20\, \mathrm{{}^\circ C}$ and heat transfer coefficient between steel and air $h = 7.9\ \mathrm{W/K\,m^2}$. The wafer stage is subjected to heat loads coming from the UV exposure, from the motion table below the stage and from the motion actuators, see Figure \ref{fig_WS_cont}. In this section, we derive the thermoelastic model of the wafer stage.

\subsubsection{Continuum representation}\hfill\\
In general, an accurate thermomechanical model can become complex as it must account for the strong coupling between thermal and mechanical fields, material nonlinearities and complex boundary conditions. In the scope of high-precision lithography equipment, the use of pure and structured materials as well as the small temperature variations justify the introduction of the following assumptions:
\begin{assumption}[Homogeneity and Isotropy]\label{ass_Hom}
    Spatial and directional invariance of material properties.
\end{assumption}
\begin{assumption}[Temperature invariance of CTE]\label{ass_CTE}
    The coefficient of thermal expansion (CTE) of materials is assumed to be temperature independent.
\end{assumption}
\begin{assumption}[Elastic deformations only]\label{ass_elast}
    The deformation of a solid is elastic when reversible, plastic for permanent changes and brittle when the solid breaks. Only elastic deformations are considered.
\end{assumption}
\begin{assumption}[Partial thermal-deformation coupling]\label{ass_coupl}
    Only the effect of temperature on deformation is considered. The heat generated by deformation is neglected.
\end{assumption}
\begin{assumption}[Linear quasi-static thermoelasticity]\label{ass_lin_quasiStat}
    The inertial term is neglected and the entire dynamics is linearized around a reference temperature.
\end{assumption}

\begin{figure}[t]
    \centering
    \includegraphics[width=\columnwidth]{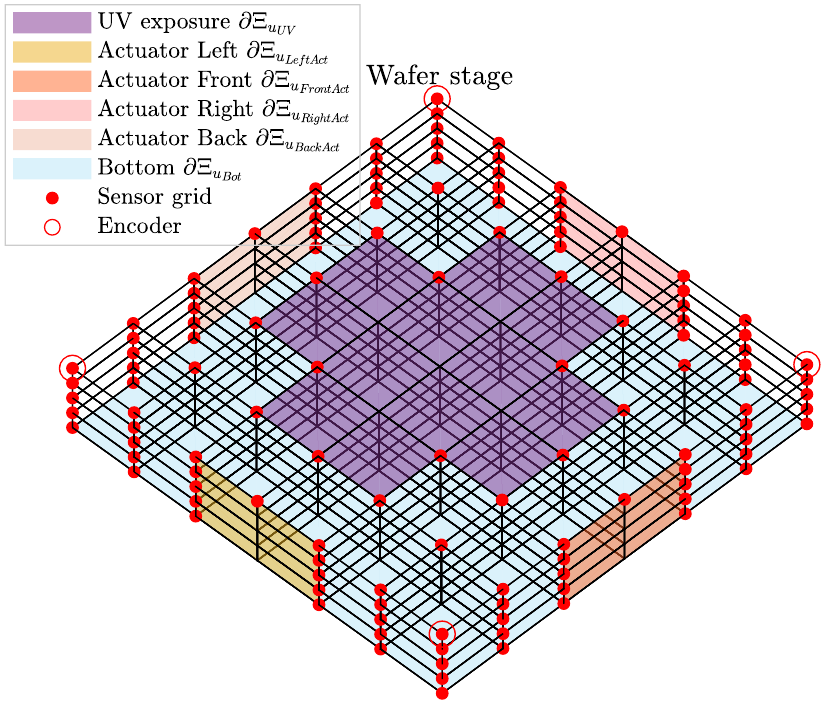}
    \caption{Discretized wafer stage model.}
    \label{fig_real_setup}
\end{figure}

Using the assumptions, the model is derived. When no heat is generated within the block, the heat conservation law is
\begin{equation}\label{eq_heat_conservation}
    -\nabla \cdot q = c_p \rho \frac{\partial \theta}{\partial t}, \qquad  t\geq 0,\xi\in \Xi
\end{equation}
with $\xi\in\Xi$ the spatial coordinate, the time $t$, $\theta(t,\xi) = T - T_\infty$ the temperature variation of the object from the environment temperature $T_\infty = 293.15\ \mathrm{K}$, and $q(t,\xi)$ the heat flux. To describe heat conduction, Fourier's law is used to characterize the heat flux $q = -\kappa \nabla \theta$. Substituting this in \eqref{eq_heat_conservation} gives the heat conduction equation:
\begin{equation}\label{eq_heat_cond}
    \kappa \nabla^2 \theta = c_p \rho \frac{\partial \theta}{\partial t}, \qquad  t\geq 0,\xi\in \Xi.
\end{equation}
The partial differential equation \eqref{eq_heat_cond} is completed by adding boundary and initial conditions. For the boundary $\partial\Xi$, the outer surface of the block is split into two non-overlapping parts, $\partial\Xi = \partial\Xi_u \cup\partial\Xi_h$, $\partial\Xi_u \cap\partial\Xi_h = \emptyset$. The first part, $\partial\Xi_u$, contains several areas on which heat load is applied. In this work, $n_u = 6$ different thermal loads are considered, see Figures \ref{fig_WS_cont} - \ref{fig_real_setup}. The corresponding boundary conditions are given by
{\mathtoolsset{showonlyrefs=false}
\begin{equation}\label{eq_surf_heat}
\begin{gathered}
    n_i^\top q = -q_{u_i} \Rightarrow n_i^\top\kappa \nabla \theta = q_{u_i}, \quad  \xi\in\partial\Xi_{u_i}\subset \partial\Xi_u,\\ i\in\{\mathrm{UV},\mathrm{Bot},\mathrm{LeftAct},\mathrm{FrontAct},\mathrm{RightAct},\mathrm{BackAct}\}
\end{gathered}
\end{equation}}%
with $n_i$ the unit outer normal to the surface $i$ and $q_{u_i}$ the heat flux in $\mathrm{W/m^2}$ corresponding to heat load $i$ applied on $\partial\Xi_{u_i}$. On the second part of the outer surface, $\partial\Xi_h$, a convective heat transfer condition is taken:
{\mathtoolsset{showonlyrefs=false}
\begin{equation}\label{eq_conv_BC}
    n^\top q = h (T - T_\infty) = h\theta \Rightarrow n^\top\kappa \nabla \theta = -h\theta, \quad \xi\in \partial\Xi_h,
\end{equation}}%
with $n$ the unit outer normal to the surface(s) of $\partial\Xi_h$. A constant initial condition temperature variation is assumed,
{\mathtoolsset{showonlyrefs=false}
\begin{equation}
    \theta(0,\xi) = \theta_0, \qquad \xi\in\Xi.
\end{equation}}%

The coupling temperature to displacement is obtained by incorporating the thermal strain
{\mathtoolsset{showonlyrefs=false}
\begin{equation}\label{eq_th_str}
    \varepsilon = \alpha (T - T_\infty) = \alpha \theta
\end{equation}}%
in the strain-displacement equation 
{\mathtoolsset{showonlyrefs=false}
\begin{equation}\label{eq_str_displ}
    \varepsilon = \nabla \gamma, \qquad t\geq 0,\xi\in \Xi
\end{equation}}%
with $\gamma(t,\xi)\in\R^3$ the thermal-induced displacement field, in the 3 different directions. We assume no displacement at temperature $T = T_\infty$. In the application under study, we are not interested in the entire displacement field $\gamma$ but only at the encoders located at the 4 top vertices of the wafer stage (see circles in Figure \ref{fig_real_setup}). The output of interest $z\in\R^{n_z=12}$ is then
{\mathtoolsset{showonlyrefs=false}
\begin{equation}\label{eq_z_cont}
    z(t) = \gamma(t,\xi),\quad t\geq 0, \xi\in\{-0.15,0.15\}^2\times\{0.025\}.
\end{equation}}%
Similarly, the $n_y$ point temperature sensors can only be positioned at particular locations. The allowed locations are only on the outer surface of the wafer stage where convection occurs, i.e., within $\partial\Xi_h$,  because it is physically unfeasible to place sensors inside the block or between components (actuators, wafer, etc.). The temperature measurements $y\in\R^{n_y}$ are then defined by
{\mathtoolsset{showonlyrefs=false}
\begin{equation}\label{eq_y_cont}
    y(t) = \theta(t,\xi_i),\qquad t\geq 0, \xi_j\in\partial\Xi_h, j\in\{1, \dots, n_y\}.
\end{equation}}%

Equations \eqref{eq_heat_cond}--\eqref{eq_y_cont} form the continuous-time, distributed representation of the heat-displacement dynamics of the wafer stage. This representation omits uncertainties, while in reality, inaccuracies arise from sensor noise and imperfect knowledge of the heat loads and initial conditions. These are introduced below along with the spatial and temporal discretization.

\subsubsection{Discretization and uncertainty modelling}

A discrete-time, finite-dimensional linear time invariant (LTI) system is obtained by discretizing the model \eqref{eq_heat_cond}--\eqref{eq_y_cont}. Hereto, the finite element method is used to discretize the spatial domain. Specifically, linear hexahedron elements, also called 8-node bricks, are used (Chapter 3 in \cite{lewis_fundamentals_2004} and Chapter 2 in \cite{dhondt_finite_2004}) such that the length and width of the box contain 6 hexahedrons and the height contains 4 (see Figure \ref{fig_real_setup}). In total, the spatial domain contains 144 hexahedrons and $N=245$ nodes located at $\xi_i\in\Xi,\, i\in\{1,\dots,N\}$. Time is also discretized using the zero-order-hold method with time step $\Delta t = 0.1\,\mathrm{s}$. 

Two uncertainties are added to the model: $v$ the sensor noise and $w$ the heat disturbance. The heat loads are composed of a known part $u$ and an unknown part $w$, both applied on the same area. The resulting discrete-time stochastic state-space model representation is given by
\begin{equation}\label{eq_sys_stoch}
    \begin{aligned}
        x_{k+1} &= Ax_k + B u_k + B w_k\\ 
        y_k &= Cx_k + v_k\\
        z_k &= C_z x_k
    \end{aligned}
\end{equation}
with the discrete time index $k$, the state $x_k\in\mathbb{R}^N$ containing all the nodal temperature variation $\theta(t_k,\xi_i), i\in\{1,\dots,N\}$, $u_k\in\R^{n_u}$ the known part of the heat loads, $z_k\in\R^{n_z}$ the thermal-induced displacement at the encoders, $y_k\in\R^{n_y}$ the temperature measurements. Moreover, we assume the uncertainties $w$, $v$ to be zero-mean Gaussian white noises and the initial state $x_0$ to be a Gaussian random variable:
\begin{equation}\label{eq_as_wvx0}
        w_k\sim\mathcal{N}(0,Q),\ v_k\sim\mathcal{N}(0,R),\ x_0\sim\mathcal{N}(\hat{x}_{0|0},P_{0|0})
\end{equation}
with known symmetric covariance matrices $Q\succeq 0$, $R\succ 0$, $P_{0|0}\succeq 0$ and known initial estimate $\hat{x}_{0|0}$. In addition, the noises and initial state are mutually independent:
\begin{equation}\label{eq_as_ind}
    x_0 \ind w_0 \ind \dots\ind w_k \ind v_1 \ind \dots \ind v_k.
\end{equation}

The matrix $C\in\{0,1\}^{n_y\times N}$ is a binary matrix that represents the sensor layout. It selects with one $1$ per row the node at which the temperature is measured. The sensor positions are chosen among $124$ available discretized positions (red dots in Figure \ref{fig_real_setup} which are part of $\partial\Xi_h$).

Now that we have a model describing the thermoelactic dynamics of the wafer stage, the sensor placement and observer design problem \eqref{eq_comp_criterion} can be solved sequentially. First, the minimization over the observer design is performed.


\section{OPTIMAL OBSERVER}\label{sec_out_obs}
In this section, the minimization in \eqref{eq_comp_criterion} over the observer design $O$ is performed. It is known that the optimal observer in the minimum-variance sense is the Kalman filter as implied by its optimality criterion (see Section 4.5 in \cite{speyer_stochastic_2008}). This observer is also optimal for estimating the performance output $z$ by applying the map $C_z$ to the state estimate. However, this might not be the most computationally efficient approach as the entire state must be estimated which can be of high dimension compared to the output, see Aspects \ref{asp_out_est} and \ref{asp_sens}. Therefore, we design an optimal functional observer in the minimum-variance sense \eqref{eq_comp_criterion}. 

\subsection{Optimal functional observer}\label{sec_out_obs_der}
The optimal functional observer returns an estimate $\hat{z}_{k|k}$ based on past and present measurements $y^k=\{y_1,y_2,\dots,y_k\}$ that minimizes the error $\mathcal{E}$ in \eqref{eq_est_perf}, rewritten as
\begin{equation}\label{eq_out_est_cost}
    \min_{\{\hat{z}_{k|k}\}_{k=1}^{k_f}}\sum_{k=1}^{k_f} \E[\|z_k - \hat{z}_{k|k}\|^2].
\end{equation}
By Lemma 2.5 in \cite{kumar_stochastic_1986}, the optimal functional estimator is of the form
\begin{equation}\label{eq_out_est}
    \hat{z}_{k|k} := \E[z_k|y^k] =\E[z_k] + \sum_{l=1}^{k}\alpha_{k,l} (y_l-\E[y_l]),
\end{equation}
where $\alpha_{k,l}$ are the estimator gains.

For simplifying the computations, we assume $\E[x_{0}] = \hat{x}_{0|0} = 0$ and $u_k = 0\, \forall k$. It follows that $\E[z_k]=C_zA^k\E[x_0] = 0$ and $\E[y_k] = CA^k\E[x_0]=0$ such that \eqref{eq_out_est} becomes
\begin{equation}\label{eq_out_est_spl}
    \hat{z}_{k|k} =\sum_{l=1}^{k}\alpha_{k,l} y_l.
\end{equation}

Before showing how the observer gains $\alpha_{k,l}$ are computed, we first write the system dynamics, the estimator dynamics and the cost function in lifted (time-stacked) matrix form using
\begin{equation}\label{eq_out_est_mf_zwv}
    \underline{z} = \begin{bmatrix}
        z_1\\
        z_2\\
        \vdots\\
        z_{k_f}
    \end{bmatrix},\quad
    \underline{x}_{w} = \begin{bmatrix}
        x_0\\
        w_0\\
        \vdots\\
        w_{k_f-1}
    \end{bmatrix},\quad
    \underline{v}=\begin{bmatrix} 
        v_1\\
        v_2\\
        \vdots\\
        v_{k_f}
    \end{bmatrix}.
\end{equation}
The system dynamics \eqref{eq_sys_stoch} and estimator dynamics \eqref{eq_out_est_spl} are rewritten as follows ($u_k = 0$):
\begin{equation}\label{eq_sys_stocha_out_est_dyn_mf}
    \underline{z} = M_{C_z} \underline{x}_{w}, \quad\hat{\underline{z}} = \alpha (M_C \underline{x}_{w} + \underline{v})
\end{equation}
with 
\begin{equation}\label{eq_out_est_MCz_MC}
    \begin{gathered}
    M_{C_z} = \begin{bmatrix}
        C_zA & C_z B & 0 & \cdots  & 0\\
        C_z A^2 & C_zAB & C_z B & \ddots & \vdots\\
        \vdots & &&\ddots& 0\\
        C_z A^{k_f} & C_zA^{k_f-1}B & \cdots & & C_z B\\
    \end{bmatrix},\\ \quad M_C = \begin{bmatrix}
        CA & C B & 0 & \cdots  & 0\\
        C A^2 & CAB& C B & \ddots & \vdots\\
        \vdots & &&\ddots& 0\\
        C A^{k_f} & CA^{k_f-1}B & \cdots & & C B\\
    \end{bmatrix},
\end{gathered}
\end{equation} 
\begin{equation}\label{eq_out_est_alpha}
    \alpha = \begin{bmatrix}
        \alpha_{1,1} & 0 & \cdots  &0\\
        \alpha_{2,1} & \alpha_{2,2} & \ddots &\vdots\\
        \vdots &&\ddots&0\\
        \alpha_{k_f,1} &\cdots &\cdots&\alpha_{k_f,k_f}
    \end{bmatrix}.
\end{equation}
With \eqref{eq_out_est_spl} and \eqref{eq_out_est_alpha}, the minimization problem \eqref{eq_out_est_cost} becomes
\begin{equation}\label{eq_out_est_cost_mf}
    \min_{\alpha} \E[\|\underline{z}-\hat{\underline{z}}\|^2].
\end{equation}
We also denote the covariances as block diagonal matrices:
\begin{equation}\label{eq_out_est_PQ_R}
    \begin{gathered}
        P_Q := \E[\underline{x}_{w}\underline{x}_{w}^\top] = \begin{bmatrix}
            P_{0|0} &0 &\cdots &0\\
            0 & Q & \ddots & \vdots\\
            \vdots & \ddots& \ddots  &0\\
            0 & \cdots &0 &Q\\
        \end{bmatrix},\\
        R_R := \E[\underline{v}\underline{v}^\top] = \begin{bmatrix}
            R & &0\\
            &\ddots &\\
            0&&R
        \end{bmatrix}.
    \end{gathered}
\end{equation}

We present two approaches to compute the optimal observer parameters $\alpha_{k,l}$. The first approach shows how to compute all the gains at once, which is useful when the time horizon $k_f$ is known in advance. In that way, all the gains can be computed offline, i.e., before running the observer. The second approach shows how to compute the gains per time step. This is useful when the gains are computed while the observer is running. This approach is referred as the online gain computation.

\subsubsection{Offline gain computation}
The offline derivation and expression of the gain $\alpha$ are given by the following theorem.
\begin{theorem}[Offline optimal functional observer design]\label{th_OutObs_Off}
    For the discrete LTI stochastic system \eqref{eq_sys_stoch} under Gaussian assumptions \eqref{eq_as_wvx0}--\eqref{eq_as_ind}, the functional observer minimizing \eqref{eq_out_est_cost} is given by \eqref{eq_out_est_spl} with
    \begin{equation}
        \alpha = \mathfrak{L}(M_{C_z} P_Q M_C^\top S_L^{-1^\top})S_L^{-1},\label{eq_out_est_a}
    \end{equation}
    where $M_{C_z}$, $M_C$, $\alpha$, $P_Q$ and $R_R$ are defined in \eqref{eq_out_est_MCz_MC}, \eqref{eq_out_est_alpha} and \eqref{eq_out_est_PQ_R} respectively, $S_L$ is the lower triangular Cholesky factor of $S := M_CP_QM_C^\top + R_R$ and $\mathfrak{L}$ is the operator that selects the lower triangular part of its argument. The resulting minimum cost is given by
    \begin{gather}\label{eq_out_obs_min_cost}
        \frac{1}{k_f}\tr\left[(\alpha S_L - M_{C_z} P_QM_C^\top S_L^{-1^\top})(\alpha S_L - M_{C_z} P_QM_C^\top S_L^{-1^\top})^\top\nonumber\right.\\\left. + M_{C_z} P_Q M_{C_z}^\top - M_{C_z}P_QM_C^\top S^{-1} M_C P_Q M_{C_z}^\top\right].
    \end{gather}
\end{theorem}
\begin{proof}
    See Appendix \ref{ssec_AppTh1}.
\end{proof}

\subsubsection{Online gain computation}
Here, the objective is to compute the optimal gains at time step $k+1$ knowing the optimal gains at time $k$. In other words, we aim at finding the new row $\alpha_{k+1,1:k+1}$ of the gain matrix in \eqref{eq_out_est_alpha} knowing the previous rows. Let us first introduce an augmented gain matrix:
\begin{equation}\label{eq_alphaplus}
    \alpha^+ = \begin{bmatrix}
        \alpha_{1:k,1:k} & 0\\
        \alpha_{k+1,1:k} & \alpha_{k+1,k+1}
    \end{bmatrix}
\end{equation}
with $\alpha_{1:k,1:k}$ the known lower triangular matrix containing the gains up to time step $k$, $\alpha_{k+1,1:k}$ and $\alpha_{k+1,k+1}$ the gains at time step $k+1$ with $\alpha_{k+1,1:k} = [\alpha_{k+1,1}\ \alpha_{k+1,2} \ \dots\ \alpha_{k+1,k}]$. Similarly, we denote
\begin{equation}\label{eq_PQplus_Rplus}
    P_Q^+ = \begin{bmatrix}
        P_Q & 0\\
        0 & Q
    \end{bmatrix},\quad R_R^+ = \begin{bmatrix}
        R_R & 0\\
        0 & R
    \end{bmatrix},
\end{equation}
\begin{equation}
    M_{C_z}^+ 
    =\begin{bmatrix}
        M_{C_z} &0\\
        M_{C_{z_{end,1:k}}}^+ & C_zB\\
    \end{bmatrix},\label{eq_MCzplus}
\end{equation}
\begin{equation}
    M_C^+ 
    =\begin{bmatrix}
        M_C &0\\
        M_{C_{end,1:k}}^+ & CB\\
    \end{bmatrix}\label{eq_MCplus}
\end{equation}
with $M_{C_{z_{end,1:k}}}^+ = \begin{bmatrix} C_z A^{k+1} & C_zA^{k}B & \dots & C_zAB\end{bmatrix}$ and $M_{C_{end,1:k}}^+ = \begin{bmatrix} C A^{k+1} & CA^{k}B & \cdots &CAB\end{bmatrix}$. The matrix $S$ at time $k+1$ is denoted by $S^+$ and is given as 
\begin{align}
    S^+ &= M_C^+ P_Q^+ M_C^{+^\top} + R_R^+\\
    &=\begin{bmatrix}
        M_C P_QM_C^\top + R_R & M_CP_QM_{C_{end,1:k}}^{+^\top}\\
        M_{C_{end,1:k}}^{+}  P_QM_C^\top & S_{22}^+
    \end{bmatrix}\\
    &=\begin{bmatrix}
        S & S_{12}^+\\
        S_{12}^{+^\top} & S_{22}^+
    \end{bmatrix},\label{eq_out_est_SLplus}
\end{align}
where
\begin{equation}
    S_{22}^+ = M_{C_{end,1:k}}^{+}P_QM_{C_{end,1:k}}^{+^\top} + CB Q B^\top C^\top + R.
\end{equation}

The online derivation and expression of the gains at time step $k+1$ are given by the following theorem.

\begin{theorem}[Online optimal functional observer design]\label{th_OutObs_Onl}
    For the discrete LTI stochastic system \eqref{eq_sys_stoch} under Gaussian assumptions \eqref{eq_as_wvx0}--\eqref{eq_as_ind}, the functional observer minimizing \eqref{eq_out_est_cost} is given by \eqref{eq_out_est_spl} with the updated gains of \eqref{eq_alphaplus} given by
    \begin{align}
        \alpha_{k+1,1:k} &=M_{C_{z_{end,1:k}}}^+ P_QM_C^\top S_L^{-\top}S_L^{-1}\nonumber\\
        &\quad + M_{C_{z_{end,1:k}}}^+ P_QM_C^\top(S_{L}^{+^{-1}})_{21}^\top(S_{L}^{+^{-1}})_{21}\nonumber\\
        &\quad + M_{C_{z_{end,1:k}}}^+ P_Q M_{C_{end,1:k}}^{+^\top}(S_{L}^{+^{-1}})_{22}^\top(S_{L}^{+^{-1}})_{21}\nonumber\\
        &\quad +C_zB Q B^\top C^\top(S_{L}^{+^{-1}})_{22}^\top(S_{L}^{+^{-1}})_{21}\label{eq_out_obs_k1_1}\\
        \alpha_{k+1,k+1} &=M_{C_{z_{end,1:k}}}^+ P_QM_C^\top(S_{L}^{+^{-1}})_{21}^\top(S_{L}^{+^{-1}})_{22}\nonumber\\
        &\quad + M_{C_{z_{end,1:k}}}^+ P_Q M_{C_{end,1:k}}^{+^\top}(S_{L}^{+^{-1}})_{22}^\top (S_{L}^{+^{-1}})_{22}\nonumber\\
        &\quad + C_zB Q B^\top C^\top(S_{L}^{+^{-1}})_{22}^\top (S_{L}^{+^{-1}})_{22},\label{eq_out_obs_k1_2}
    \end{align}
    $\forall k>1$, where $M_{C_z}$, $M_C$, $M_{C_{z_{end,1:k}}}^+$, $M_{C_{end,1:k}}^+$,$P_Q$ and $R_R$ are defined in \eqref{eq_out_est_MCz_MC}, \eqref{eq_MCzplus}, \eqref{eq_MCplus} and \eqref{eq_out_est_PQ_R} respectively, and $(S_{L}^{+^{-1}})_{21}$, $(S_{L}^{+^{-1}})_{22}$ are blocks of the inverse of the lower triangular Cholesky factor of $S_{L}^+$ $S^+$ defined in \eqref{eq_out_est_SLplus}.
\end{theorem}
\begin{proof}
    See Appendix \ref{ssec_AppTh2}.
\end{proof}

The functional observer derived in this section is the optimal observer $O^*$ minimizing \eqref{eq_est_perf}. This alternative observer is a function of $C$, $P_{0|0}$, $Q$, $R$ and all the system matrices. In the next section, we compare the functional observer with the conventional Kalman filter.

\subsection{Functional observer vs. Kalman filter}\label{sec_compTime_outObs_VS_KF}
\begin{figure}[t]
    \centering
    \includegraphics[width = \columnwidth]{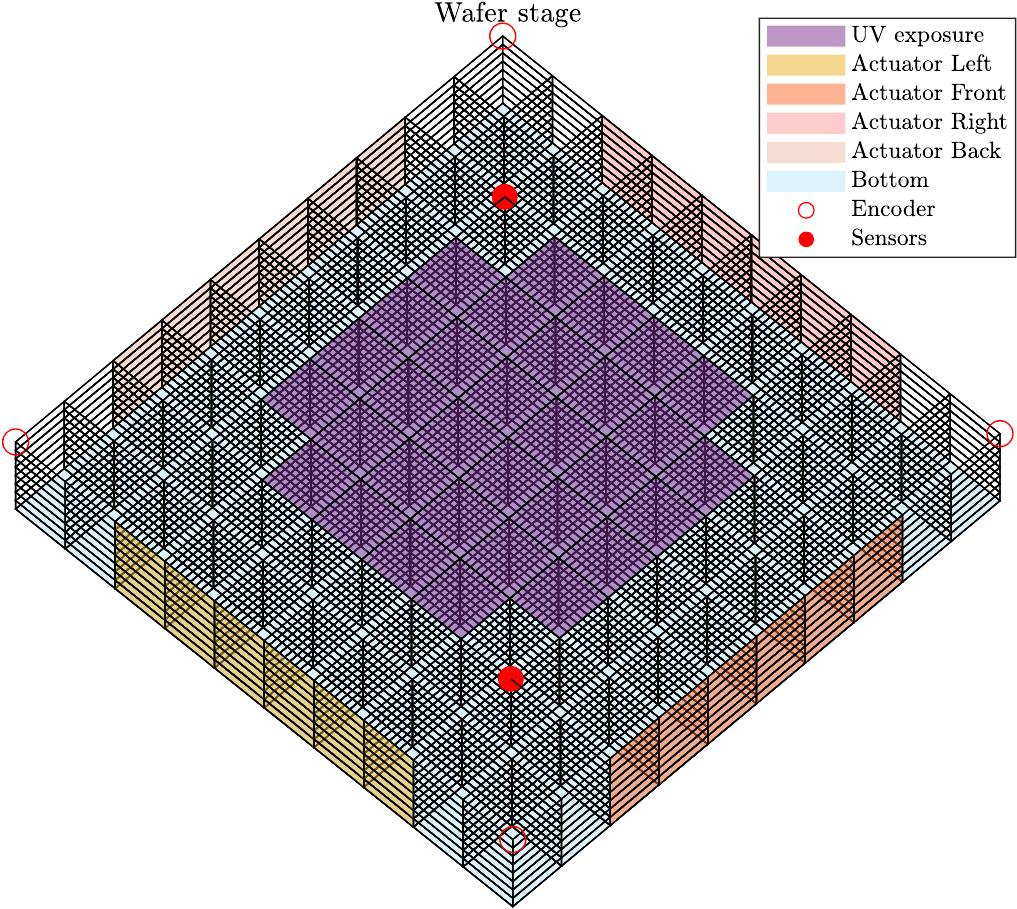}
    \caption{Discretized wafer stage system for the observers' comparison.}
    \label{fig_out_obs_exp_setup}
\end{figure}

For this comparison, we consider a similar setup as in Figure \ref{fig_real_setup}, but with a finer mesh. The reason is to emphasize the benefit of the functional observer for systems of large dimension, which are  usually encountered in industrial applications. We divided the length and width in 10 elements and the height in 8 such that the mesh contains 1089 nodes, i.e., $x\in\R^{1089}$. Similarly, there are 6 heat disturbances $w\in\R^{6}$, 12 thermal-induced displacement outputs $z\in\R^{12}$, and two temperature measurements $y\in\R^{2}$, see Fig.\ \ref{fig_out_obs_exp_setup}. We also assume no heat inputs $u=0$ and a zero initial condition $\theta_0=0=x_0$.

\begin{figure}[b] 
    \centering
    \includegraphics[width = 0.92\columnwidth]{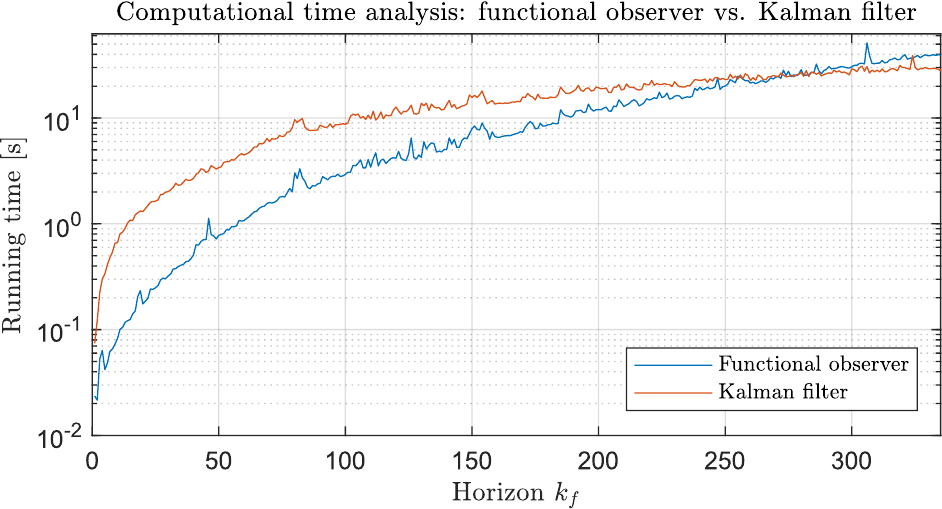}
    \caption{Comparison of the computational time of the functional estimator versus the Kalman filter.}
    \label{fig_outObsVSKF} 
\end{figure}

The two observers differ in their computational time. In Figure \ref{fig_outObsVSKF} we compare their running time for different time horizons $k_f$. We observe that the functional observer is faster than the Kalman filter for horizons $k_f<280$. A basic complexity analysis is performed in the Appendix \ref{sec_out_obs_Complexity}. This analysis confirms that the complexity of the functional observer remains lower than the Kalman filter for short estimation horizon $k_f$ and low dimensions of measurements, outputs and disturbances compared to the state, i.e, $n_y,n_z,n_w\ll n$. This computational benefit is particularly relevant as it can reduce the computational time needed for solving the sensor and observer design problem for industrial thermoelastic systems that are typically composed of few hundreds of thousands of states with tens of inputs, measurements and outputs (Aspect \ref{asp_sens}). Moreover, we only desire short-horizon estimation performance hence $k_f$ is relatively small (Aspect \ref{asp_est_int}). 

Regarding estimation accuracy, both the functional observer and the Kalman filter are optimal as they solve the same estimation problem (\ref{eq_out_est_cost}).

Still, one potential limitation of this functional observer is its memory usage. For computing the observer gains, large matrices are computed, increased and stored at each iteration. This is a drawback compared to the Kalman filter which has a memory usage independent of the number of time steps. 

Finally, some nuances are necessary about the efficiency of the implementation of the two observers. Instead of presenting the Kalman filter in its classical covariance form, other variants could have been used for including the factored form, the information filter \cite{verhaegenNumericalAspectsDifferent1986}. For the functional estimator, its representation and derivation might not yet be the most efficient one. Specific matrix structures and properties like sparsity or symmetry could potentially decrease the computational time and memory complexity. This is left for future research.
\section{SURROGATE OBJECTIVES FOR OPTIMAL SENSOR PLACEMENT}\label{sec_cost_fct}
From the combined sensor-observer design problem \eqref{eq_comp_criterion}, the minimization over the observer has been solved in Section \ref{sec_out_obs}. With the optimal observer $O^*$ given (Kalman filter or functional observer), the minimization problem \eqref{eq_comp_criterion} becomes 
\begin{equation}\label{eq_FH_Cov_tr}
    \min_{C\in\Omega_C}\mathcal{E}(C,O^*) =  \min_{C\in\Omega_C}\frac{1}{k_f}\sum_{k=1}^{k_f}\tr[P_{z_{k|k}}(C)],
\end{equation} 
where $P_{z_{k|k}}(C):=\mathbb{E}\left[(z_k - \hat{z}_{k|k}) (z_k - \hat{z}_{k|k})^\top\right]$ is the output estimation error covariance matrix for a given sensor layout $C$, and $\mathcal{E}(C,O^*)$ is the associated estimation performance. The dependence of $P_{z_{k|k}}$ on $C$ is omitted below to simplify the notation.

Finding the optimal sensor configuration $C$, i.e., the solution of \eqref{eq_FH_Cov_tr}, is challenging: the cost function is nonlinear and has no modularity properties \cite{jawaidSubmodularityGreedyAlgorithms2015}. Moreover, its feasible set grows combinatorially with the problem dimension. It is also NP-hard as shown in the following theorem.

\begin{theorem}
    For an LTI stochastic system \eqref{eq_sys_stoch} with a Kalman filter, the optimization problem \eqref{eq_FH_Cov_tr} is NP-hard.
\end{theorem}
\begin{proof}
    The proof follows a similar reasoning as in \cite{zhang_sensor_2017}: we give reductions from the $0$-$1$ knapsack problem to the optimization problem \eqref{eq_FH_Cov_tr}. First recall that the $0$-$1$ knapsack problem is NP-hard and is defined as
    \begin{equation}
        \max_\pi \sum_{i=1}^{n} \pi_i a_i\quad \text{s.t. } \sum_{i=1}^{n} \pi_i b_i \leq \bar{b},\quad \pi\in\{0,1\}^n.
    \end{equation}
    Take a simpler instance of the problem \eqref{eq_FH_Cov_tr} with $k_f = 1, A=0_{n\times n}, R = r I_{n\times n}$, the sensor candidate grid $C_{cand} = I_{n\times n}$, the decision variable $\pi\in\{0,1\}^n$, the constraint on the number of sensors $\sum_{i=1}^{n}\pi_i \leq n_y$ and the disturbance effect on the state
    \begin{equation}
        BQB^\top =\begin{bmatrix}
            w_1&&0\\
            &\ddots &\\
            0&& w_n
        \end{bmatrix}.
    \end{equation}
    The sensor placement matrix becomes $C = \text{diag}(\pi) C_{cand} = \text{diag}(\pi)$.
    By the prediction and update covariance equations of the Kalman filter, we have $P_{1|0} = BQB^\top$ and
    \begin{equation*}
        P_{1|1} = P_{1|0} - P_{1|0}\text{diag}(\pi) \begin{bmatrix}
            \frac{1}{\pi_1^2 w_1 + r}&&0\\
            &\ddots &\\
            0&& \frac{1}{\pi_n^2 w_n + r}
        \end{bmatrix}\text{diag}(\pi) P_{1|0}
    \end{equation*}
    Then, the diagonal entries of $P_{1|1}$ equal $w_i$ when $\pi_i = 0$ and $w_i - \frac{w_i^2 }{w_i + r}$ otherwise, such that the estimation gain of adding one sensor is $\frac{w_i^2 }{w_i + r}$. In this situation, we observe that the problem \eqref{eq_FH_Cov_tr} is equivalent to 
    \begin{equation}\label{eq_max_NP}
        \max_\pi \sum_{i=1}^{n} \pi_i \frac{w_i^2 }{w_i + r}\quad \text{s.t. } \sum_{i=1}^{n} \pi_i = n_y,\quad \pi\in\{0,1\}^n,
    \end{equation}
    which is the $0$-$1$ knapsack problem with $a_i = \frac{w_i^2 }{w_i + r}$, $b_i=1$, $\bar{b} = n_y$. Then, the problem \eqref{eq_max_NP} is NP-hard as well as all the more complex instances of the problem.
\end{proof}


From a practical perspective, modularity properties of the objective function (summarized in Appendix \ref{ssec_AppMod}) are desired. Indeed, minimizing a submodular function can be done in polynomial-time \cite{lovaszSubmodularFunctionsConvexity1983}. Moreover, even if the maximization of a submodular function remains NP-hard \cite{lovaszSubmodularFunctionsConvexity1983}, solutions of a Greedy algorithm (see Algorithm \ref{algo_Greedy} in Appendix \ref{ssec_AppMod}) are suboptimal with error guarantees \cite{nemhauserAnalysisApproximationsMaximizing1978}. Therefore, in this section, several alternative sensor placement criteria are presented. We discuss their properties, advantages, limitations to decide which one can serve as a good surrogate to the computationally expensive finite-horizon estimation error criterion in \eqref{eq_FH_Cov_tr}.


\subsection{Covariance-based surrogates}
A natural surrogate metric is the trace of the infinite-horizon (steady-state) estimation error covariance,
\begin{equation}\label{eq_IF_Cov_tr}
    \min_{C\in\Omega_C} \lim_{k\rightarrow\infty}\text{tr}[P_{z_{k|k}}] = \min_{C\in\Omega_C} \text{tr}[P_{z_\infty}],        
\end{equation}
where $P_{z_\infty}$ is the steady-state \textit{a posteriori} output covariance matrix obtained from the algebraic Riccati equation of the Kalman filter. As for the finite-horizon case \eqref{eq_FH_Cov_tr}, the problem \eqref{eq_IF_Cov_tr} is NP-hard and the cost function is neither sub- nor supermodular \cite{zhang_sensor_2017}, \cite{yeComplexityApproximabilityOptimal2018}. Despite these limitations, this criterion is often used in practice, and solving the Riccati equation might be computationally cheaper than propagating the covariance matrix.

Some works propose other surrogate cost functions to acquire supermodularity. In particular, they replace the trace by the logarithm of the determinant, and use the covariance matrix of a lifted vector \cite{jawaidSubmodularityGreedyAlgorithms2015}, \cite{tzoumasSensorPlacementOptimal2016}, \cite{shamaiahGreedySensorSelection2010a}. Although the resulting optimization problem remains NP-hard, its supermodularity and nonincreasing property, as proven in \cite{shamaiahGreedySensorSelection2010a}, guarantee the solution of a greedy algorithm to be close to the global optimum (see Theorem \ref{th_bound_opt_Greedy} and Remark \ref{rmk_minmax_subsuper}).
\begin{remark}\label{rmk_logdetVStracce}
    As explained in \cite{tzoumasSensorPlacementOptimal2016} and Remark 1 of \cite{chamonApproximateSupermodularityKalman2021}, the $\log \det$ measures the log-volume of the dispersion of the error distribution which is different from the mean square error, i.e., the trace. Indeed, the minimization of a volume can be done by shrinking only one of the axes of the dispersion ellipsoid whereas for the trace, all the variances must be decreased. Therefore, the minimization of the $\log\det$ can lead to very different estimation performance than that of the trace.
\end{remark}

The $\log \det$ surrogate objective is derived by first defining the lifted dynamics. Following \cite{tzoumasSensorPlacementOptimal2016}, the lifted vector is the same as defined in \eqref{eq_out_est_mf_zwv},  
\begin{equation}\label{eq_xw}
  \underline{x}_{w} = \begin{bmatrix}
    x_0\\
    w_0\\
    \vdots\\
    w_{k_f-1}
  \end{bmatrix},
\end{equation} 
such that the measurement equation in \eqref{eq_sys_stoch} becomes
\begin{equation}
\underline{y} = O_{B} \underline{x}_{w} + \underline{v},
\end{equation}
with 
\begin{equation}
    \underline{y} = \begin{bmatrix}
        y_0\\
        \vdots\\
        y_{k_f}
    \end{bmatrix},
O_{B} =
\begin{bmatrix}
C   & 0   & \cdots & \cdots & 0\\
CA  & CB   & \ddots & & \vdots\\
CA^2 & CAB & CB &\ddots &\vdots\\
\vdots & \vdots & \vdots & \ddots &0\\
CA^{k_f} & CA^{{k_f}-1}B & \cdots &\cdots & CB
\end{bmatrix}.
\end{equation}
The covariances of $\underline{x}_{w}$ and of $\underline{v} = [v_0\ \cdots\ v_{k_f}]^\top$ have already been defined in \eqref{eq_out_est_PQ_R}. The vector $\underline{x}_{w}$ is related to the state $x$ and output $z$, see below, such that the estimation error covariance can be used in the optimization criterion. The estimation error covariance of $\underline{x}_{w}$ based on $\underline{y}$ follows from Lemma 2.5 \cite{kumar_stochastic_1986},
\begin{equation}
\mathrm{cov}(\underline{x}_{w} - \hat{\underline{x}}_{w})
= P_Q - P_Q O_{B}^\top (O_{B}P_QO_{B}^\top + R_R)^{-1}O_{B} P_Q.
\end{equation}
Using the Woodbury identity and taking the $\log\det$ yields
\begin{equation}\label{eq_logdet_xw}
\log \det
\left(\mathrm{cov}(\underline{x}_{w} - \hat{\underline{x}}_{w})\right)
=-\log \det(P_Q^{-1}+ O_{B}^\top R_R^{-1} O_{B}).
\end{equation}
The surrogate objective \eqref{eq_logdet_xw} is supermodular and nonincreasing as the covariance matrix can be expressed as a sum of positive semi-definite contributions, making it suitable for combinatorial optimization. The proof follows a similar reasoning to that in \cite{shamaiahGreedySensorSelection2010a}.

Using the lifted disturbance vector \eqref{eq_xw} is not fully aligned with the estimation goal as it focuses on disturbance estimation rather than on minimizing the desired estimation error of the output $z$. However, as shown in the following remarks, the $\log\det$ of the covariances associated with the lifted state or output loses supermodularity. While this property can be recovered by replacing the standard determinant by the pseudo determinant (the product of the nonzero eigenvalues), the resulting minimizations become equivalent to minimizing directly $ \log\det(\mathrm{cov}(\underline{x}_{w} - \hat{\underline{x}}_{w}))$ defined in \eqref{eq_logdet_xw}. Consequently, only \eqref{eq_logdet_xw} is retained as potential surrogate objective.

\begin{remark}[Relationship between the lifted state $\log\det$ and the lifted disturbance $\log\det$]\label{rmk_rel_Lifted_state_dist}
    The lifted state and disturbance vectors are related via
    \begin{equation}
    \underline{x} = \begin{bmatrix}
        x_0\\
        x_1\\
        \vdots\\
        x_{k_f}
    \end{bmatrix} = 
    A_{ext} B_{ext} \underline{x}_{w},
    \end{equation}
    with
    \begin{equation}
        A_{ext} = 
        \begin{bmatrix}
        I & 0 & \cdots & 0\\
        A & I &\ddots & \vdots\\
        \vdots & \ddots & \ddots & 0\\
        A^{k_f} & \cdots & \cdots & I
        \end{bmatrix}, 
        B_{ext} = \begin{bmatrix}
        I & 0 & \cdots & 0\\
        0 & B &\ddots & \vdots\\
        \vdots & \ddots & \ddots & 0\\
        0 & \cdots & 0 & B
        \end{bmatrix}, 
    \end{equation}
    such that 
    \begin{equation}\label{eq_cov_x}
    \mathrm{cov}(\underline{x} - \hat{\underline{x}}) = A_{ext}B_{ext} \mathrm{cov}(\underline{x}_{w} - \hat{\underline{x}}_{w}) B_{ext}^\top A_{ext}^\top \Rightarrow
    \end{equation}
    \begin{equation}\label{eq_logdet_x}
    \log\det(\mathrm{cov}(\underline{x} - \hat{\underline{x}})) = \log\det(B_{ext} \mathrm{cov}(\underline{x}_{w} - \hat{\underline{x}}_{w}) B_{ext}^\top)
    \end{equation}
    since $A_{ext}$ is lower triangular with unit diagonal entries. The $\log\det$ objective \eqref{eq_logdet_x} is not supermodular as the covariance matrix cannot be expressed as a sum of positive semi-definite contributions. Moreover, $\mathrm{cov}(\underline{x} - \hat{\underline{x}})$ is only positive \textit{semi}-definite because $B_{ext}$ has full column rank. Hence, its determinant equals $0$ for all $C$. Replacing the determinant by the pseudo-determinant yields, by Theorem \ref{Th_logpdet_identity},
    \begin{equation}
        \begin{split}
            \log\mathrm{pdet} (\mathrm{cov}(\underline{x} - \hat{\underline{x}}))  &= \log\det(\mathrm{cov}(\underline{x}_{w} - \hat{\underline{x}}_{w}))\\
            &\quad  + \log\det(  B_{ext}^\top B_{ext}),
        \end{split}
    \end{equation}
    showing that supermodularity is restored as the function is the sum of a scalar with $\log\det(\mathrm{cov}(\underline{x}_{w} - \hat{\underline{x}}_{w}))$ which is known to be supermodular. On the other hand, minimizing $\log\mathrm{pdet} (\mathrm{cov}(\underline{x} - \hat{\underline{x}}))$ becomes equivalent to minimizing directly $ \log\det(\mathrm{cov}(\underline{x}_{w} - \hat{\underline{x}}_{w}))$.
\end{remark}

\begin{remark}[Relationship between the lifted output $\log\det$ and the lifted disturbance $\log\det$]
    The lifted output and state vectors are related via
    \begin{equation}
    \underline{z} = \begin{bmatrix}
        z_0\\
        \vdots\\
        z_{k_f}
    \end{bmatrix} = C_{z_{ext}} \underline{x}, \quad C_{z_{ext}} = \begin{bmatrix}
        C_z &0 &0\\
        0 & \ddots &0\\
        0 & 0 & C_z
    \end{bmatrix}.
    \end{equation}
    By Remark \ref{rmk_rel_Lifted_state_dist}, the lifted output covariance is 
    \begin{equation}\label{eq_cov_lifted_z}
    \mathrm{cov}(\underline{z} - \hat{\underline{z}}) = C_{z_{ext}} A_{ext} B_{ext} \mathrm{cov}(\underline{x}_{w} - \hat{\underline{x}}_{w}) B_{ext}^\top A_{ext}^\top C_{z_{ext}}^\top.
    \end{equation}
    The $\log\det$ of \eqref{eq_cov_lifted_z} is not supermodular. If $C_{z_{ext}} A_{ext} B_{ext}$ has full column rank, a similar approach as in Remark \ref{rmk_rel_Lifted_state_dist} can be applied to restore supermodularity via the $\log\mathrm{pdet}$, and the minimization becomes equivalent to minimizing directly $ \log\det(\mathrm{cov}(\underline{x}_{w} - \hat{\underline{x}}_{w}))$.

    If $C_{z_{ext}} A_{ext} B_{ext}$ has full row rank, the cost function \eqref{eq_cov_lifted_z} remains not supermodular as simple examples show. Furthermore, there exists no identity of the form $\log\det(\mathrm{cov}(\underline{z} - \hat{\underline{z}})) = \log\det(\mathrm{cov}(\underline{x}_{w} - \hat{\underline{x}}_{w})) + a$, with $a$ a scalar independent of $C$. 
\end{remark}

\subsection{Observability Gramian-based surrogates}
Using the observability Gramian for placing sensors is common in literature \cite{zaniniCombinedSensorPlacement2013}, \cite{wrobelOptimalSensorPlacement2023}, \cite{summersSubmodularityControllabilityComplex2016}, as its computation is cheaper than that of the error covariance matrix. 

The observability Gramian characterizes how well a variation in the initial condition $x_0$ is perceived in the output $y$. Considering only the effect of the initial state $x_0$ (i.e., $u_k = 0 = w_k = v_k,\,\forall k$), the output "energy" is
\begin{equation}\label{eq_FH_Gram}
    \sum_{k=0}^{k_f} y_k^\top y_k  = \sum_{k=0}^{k_f} x_0^\top A^{k^\top} C^\top CA^kx_0 =: x_0^\top \mathcal{W}_{k_f} x_0,
\end{equation}
where $\mathcal{W}_{k_f}$ is the finite-horizon observability Gramian. The steady-state one is defined for a stable $A$ with $k_f\rightarrow\infty$.
As in the continuous-time case \cite{summersSubmodularityControllabilityComplex2016}, the trace of those Gramians is modular.
\begin{theorem}[Modularity of the trace of the discrete-time observability Gramian]
    The trace of the finite- and infinite-horizon discrete-time observability Gramians are modular over the measurement matrix $C$.
\end{theorem}
\begin{proof}
    The proof follows a similar reasoning as in \cite{summersSubmodularityControllabilityComplex2016}. Consider the system \eqref{eq_sys_stoch}. Suppose the sensor candidate set  $\mathcal{S}_{cand}$. For a sensor selection  $\mathcal{S}\subseteq \mathcal{S}_{cand}$, we write $C_\mathcal{S} = [ c_{s_1}^\top\ c_{s_2}^\top\ \dots ]^\top$ with ${s_i}\in \mathcal{S}$. We have,
    \begin{align*}
        \mathcal{W}_{{k_f},\mathcal{S}} &=\sum_{k=0}^{k_f-1} A^{\top^k}\sum_{s\in \mathcal{S}} c_s^\top c_s A^k\\
        &=\sum_{s\in \mathcal{S}} \sum_{k=0}^{k_f-1} A^{\top^k}c_s^\top c_s A^k = \sum_{s\in \mathcal{S}} \mathcal{W}_{{k_f},s}.
    \end{align*}
    We can swap the summation order since the indices are independent. Then, $\tr\left(\mathcal{W}_{{k_f},\mathcal{S}}\right) = \sum_{s\in \mathcal{S}} \tr\left( \mathcal{W}_{{k_f},s}\right)$ which means that the trace of the finite-horizon discrete-time observability Gramian is modular using Theorem \ref{th_mod}. The proof is similar for the infinite-horizon case.
\end{proof}

Other Gramian-based surrogates arise from different "energy" definitions. As we desire to maximize observability of $z$, we formulate Gramians as the "energy" in the displacement $z$ from temperature variations in the measurement $y$:
\begin{align}
    \sum_{k=0}^{k_f} z_k^\top z_k &= x_0^\top\sum_{k=0}^{k_f} A^{k^\top} C_z^\top C_zA^k x_0\\
    &= y_0^\top C^{\dagger^\top}\left(\sum_{k=0}^{k_f} A^{k^\top} C_z^\top C_zA^k\right) C^{\dagger} y_0\\
    &:= y_0^\top \mathcal{W}_{z_{k_f}} y_0
\end{align}
where $C^{\dagger} = C^\top (CC^\top)^{-1}$ is the right pseudoinverse of $C$. This Gramian indicates how a temperature variation at the sensor location is seen in/impacts the output $z$. It yields two sensor placement surrogates: the maximization of the finite- and infinite-horizon modified observability Gramian,
\begin{equation}\label{eq_FH_IH_out_Gram_tr}
    \max_{C\in\Omega_C} \text{tr}[\mathcal{W}_{z_{k_f}}],\qquad \max_{C\in\Omega_C} \text{tr}[\mathcal{W}_{z_{\infty}}].
\end{equation}
        
By optimizing $C$, the sensors are placed where a nodal temperature variation impacts the displacement at the encoders the most over the considered horizon. In the case of binary $C$ with a single 1 per row, those cost functions are modular as shown in the next theorem.
\begin{theorem}[Modularity of the trace of the discrete modified observability Gramian]
    Consider the system \eqref{eq_sys_stoch}. The trace of the finite- and infinite-horizon discrete-time modified observability Gramians \eqref{eq_FH_IH_out_Gram_tr} are modular over the sensor matrix $C$ when $C$ is a 0/1 matrix with only one 1 per row.
\end{theorem}
\begin{proof}
    Consider the sensor candidate set $\mathcal{S}_{cand}$ for which the sensor $i\in\mathcal{S}_{cand}$ has a binary matrix $c_i$ with one 1 per row. For a sensor selection $\mathcal{S}\subseteq \mathcal{S}_{cand}$, we write $C_\mathcal{S} = [ c_{s_1}^\top\ c_{s_2}^\top\ \dots ]^\top$ with distinct ${s_i}\in \mathcal{S}$. We observe that 
    \begin{equation}
        C_\mathcal{S}C_\mathcal{S}^\top = I \Rightarrow C_\mathcal{S}^{\dagger} = C_\mathcal{S}^\top (C_\mathcal{S} C_\mathcal{S}^\top)^{-1} = C_S^\top
    \end{equation}
    due to the binary nature of $C_\mathcal{S}$. Then,
    \begin{align*}
        \tr\left[\mathcal{W}_{z_{k_f},\mathcal{S}}\right] &=\tr\left[C_\mathcal{S}\sum_{k=0}^{k_f} A^{k^\top} C_z^\top C_zA^k C_\mathcal{S}^\top\right]\\
        &=\tr\left[\sum_{k=0}^{k_f} A^{k^\top} C_z^\top C_zA^k \left(\sum_{s\in \mathcal{S}} c_s^\top c_s\right) \right]\\
        &= \sum_{s\in \mathcal{S}} \tr\left[\sum_{k=0}^{k_f} c_s A^{k^\top} C_z^\top C_zA^k c_s^\top \right]
    \end{align*}
    We can swap the summation order above since the indices are independent. By Theorem \ref{th_mod}, the trace of the finite-horizon discrete-time modified observability Gramian is modular. The proof is similar for the infinite-horizon case.
\end{proof}
\begin{remark}
    In Chapter 3 of \cite{merks_towards_2019}, other projected Gramians are used in the context of actuator placement that could lead to Gramians defined as $C_z \mathcal{W}_{k_f} C_z^\top$, or $C_z \mathcal{W}_\infty C_z^\top$. However, those Gramians lose their energy interpretation. As we desire to preserve interpretability, these Gramians are not considered further in this work.
\end{remark}

All the sensor placement objectives, and their advantages and limitations are summarized in Table \ref{tab_sum_costs}.

\begin{table}[b] 
\centering
\caption{Summary of the sensor placement objectives.}
\resizebox{\columnwidth}{!}{%
\begin{tabular}{llll}
  Objective Formula  & Complexity & Eval. & Modularity \\
 &&Time&\\ \hline
 $C^*_{\mathcal{E}}= \underset{C\in\Omega_C}{\argmin}\frac{1}{k_f}\sum_{k=1}^{k_f}\tr[P_{z_{k|k}}]$ & NP-hard & High & None \\\hline
 $C^*_{P_{\infty}} = \underset{C\in\Omega_C}{\argmin}\ \tr[P_{z_\infty}]$ & NP-hard & Medium & None\\
 $C^*_{ld}= \underset{C\in\Omega_C}{\argmin}\log \det
\left[\mathrm{cov}(\underline{x}_{w} - \hat{\underline{x}}_{w})\right]$ & NP-hard & High & Supermod. \\
 $C^*_{\mathcal{W}_{k_f}} = \underset{C\in\Omega_C}{\argmax}\ \tr[\mathcal{W}_{z_{k_f}}]$ & Linear time & Low & Modular\\
$C^*_{\mathcal{W}_{\infty}} = \underset{C\in\Omega_C}{\argmax}\ \tr[\mathcal{W}_{z_{\infty}}]$ & Linear time & Low & Modular
\end{tabular}
}
\label{tab_sum_costs}
\end{table}

\section{INDUSTRIAL CASE STUDY ON SURROGATE SENSOR PLACEMENT OBJECTIVES}\label{sec_res}
In this section, the different surrogate sensor placement objectives introduced in Section \ref{sec_cost_fct} are compared within a case study of a 3D thermoelastic system (Figure \ref{fig_real_setup}) representing a wafer stage of a lithography machine described in Section \ref{sec_ModProb_Descr}. The estimation performance of each surrogate is evaluated through a sensitivity analysis on covariance matrices and disturbance location, with one sensor optimally placed.

\subsection{Sensitivity analyses}
For these analyses, we consider several scenarios, each with a different parameter set. In all cases, the initial condition is zero $\theta_0=0=x_0$ and a single sensor ($n_y = 1$) with measurement noise $R= 10^{-6}\, \mathrm{K}^2$ is optimally placed using an exhaustive search for each surrogate objective. 

The quality of the sensor locations $C^*_{\mathcal{E}}$, $C^*_{ld}$, $C^*_{P_{\infty}}$, $C^*_{\mathcal{W}_{k_f}}$, $C^*_{\mathcal{W}_{\infty}}$ (Table \ref{tab_sum_costs}) is assessed using the desired estimation performance $\mathcal{E}$ in \eqref{eq_FH_Cov_tr} over a 10-seconds horizon ($k_f = 100$). Since $C^*_{\mathcal{E}}$ is the minimizer of the performance metric $\mathcal{E}$, it constitutes the global optimum of the sensor placement problem \eqref{eq_FH_Cov_tr}.

In all scenarios, the disturbance covariance $Q$ is diagonal with each diagonal entry giving the heat flux variance of the six heat disturbances (defined in Section \ref{sec_ModProb_Descr}), ordered as follows: UV exposure, bottom table, and left, front, right and back actuators. Each variance is computed by squaring the corresponding standard deviation. The latter is computed by dividing the heat standard deviation by the surface on which the disturbance is applied. For instance, in $Q=\mathrm{diag}(([7,1,5,4,3,2]/\mathrm{u_{Area}})^2)\,(\mathrm{W/m}^2)^2$, the first diagonal entry is the variance of the UV heat flux. The heat standard deviation, $7 \mathrm{W}$, is divided by the UV area contained in $\mathrm{u_{Area}}$. This quantity is then squared to yield the variance. By the empirical rule of normal distributions, this means that for the UV disturbance, $68\%$ of the heat lies within $[-7,7]\,\mathrm{W}$.
  
\subsubsection[Sensitivity to P0]{Sensitivity to the initial state estimation error covariance $P_{0|0}$}
With a fixed disturbance covariance $Q=\mathrm{diag}(([7,1,5,4,3,2]/\mathrm{u_{Area}})^2)\,(\mathrm{W/m}^2)^2$, we investigate the sensitivity of the surrogate objectives to different initial covariance matrices $P_{0|0}$ presented in Table \ref{tab_val_sc_P0}\footnote{In Table \ref{tab_val_sc_P0}, all other elements of $P_{0|0}$ are set to $10^{-16}$.}. The first scenario assumes (almost) perfect initial temperature knowledge at the actuator nodes and an error variance of $0.004\,\mathrm{K^2}$ elsewhere. The second scenario assumes a better initial temperature knowledge at the non-actuator nodes, with a reduced variance of $0.0001\,\mathrm{K^2}$. The third scenario assumes (almost) perfect initial temperature knowledge at all nodes except at the back actuator, with a variance of $0.004\,\mathrm{K^2}$.

\begin{figure}[h!]
    \centering
    \includegraphics[width = .72\columnwidth]{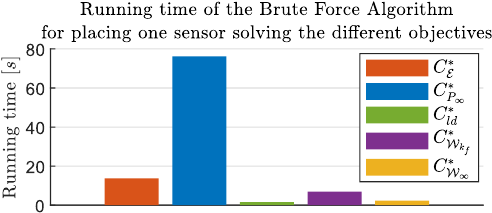}
    \caption{Running time of the brute-force algorithm for placing one sensor: Scenario 1}
    \label{fig_comp_P0_S1_time} 
\end{figure}

\begin{figure}[b]
    \centering
    \includegraphics[width = \columnwidth]{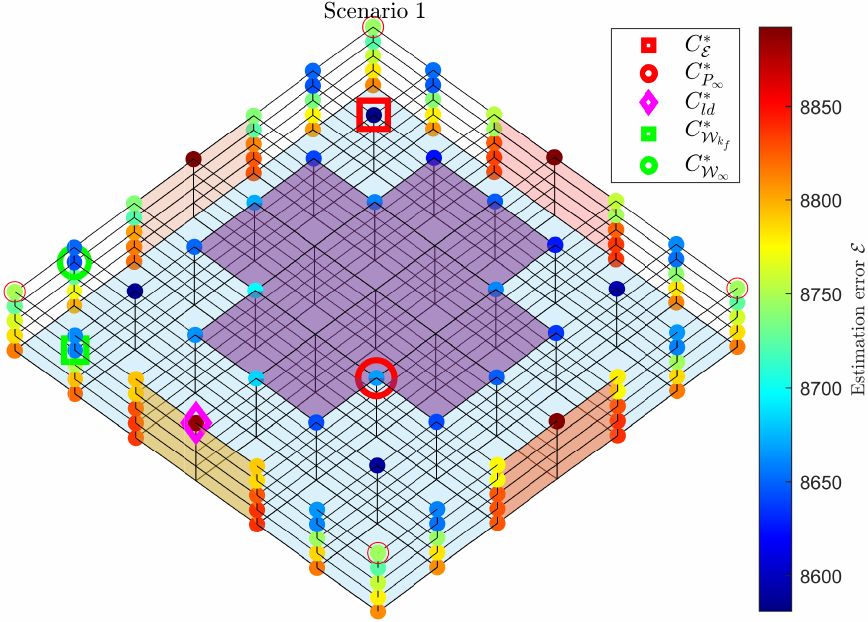}
    \caption{Optimal sensor locations - Sensitivity to $P_{0|0}$: Scenario 1.}
    \label{fig_comp_P0_S1} 
\end{figure}

\begin{figure}[t]
    \centering
    \includegraphics[width = \columnwidth]{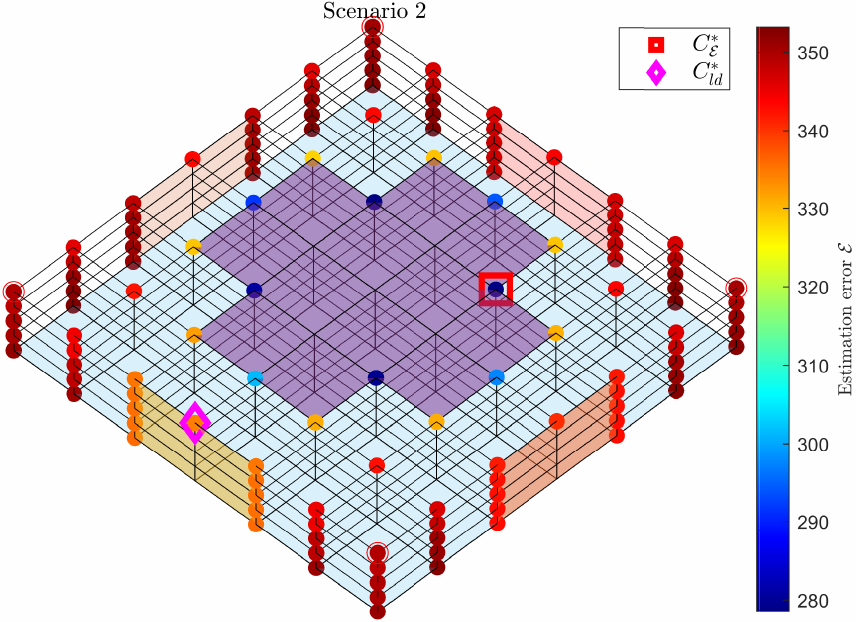}
    \caption{Optimal sensor locations - Sensitivity to $P_{0|0}$: Scenario 2}
    \label{fig_comp_P0_S2}
\end{figure}

\begin{figure}[t]
    \centering
    \includegraphics[width = \columnwidth]{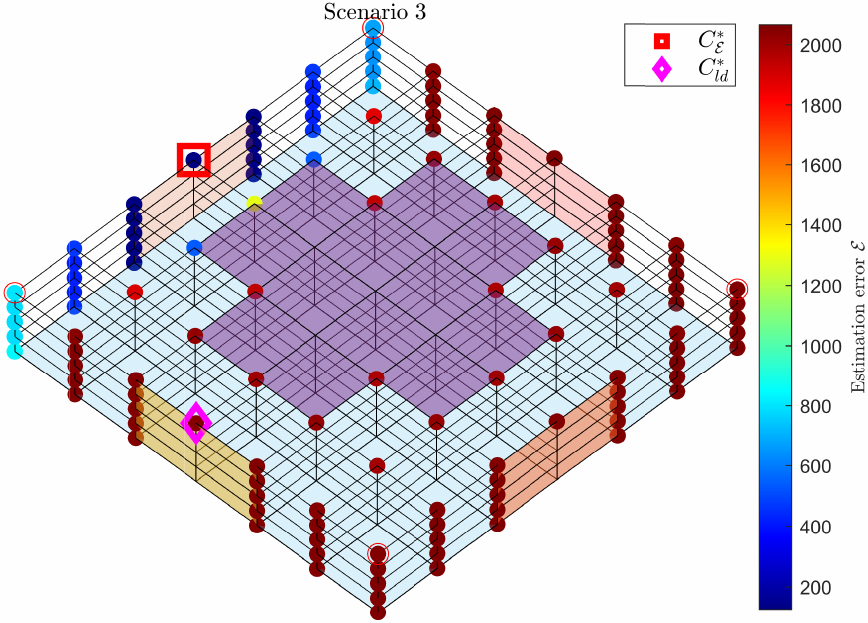}
    \caption{Optimal sensor locations - Sensitivity to $P_{0|0}$: Scenario 3}
    \label{fig_comp_P0_S3}
\end{figure}

For each scenario, the optimal sensor locations of each surrogate objective are shown in Figures \ref{fig_comp_P0_S1} -- \ref{fig_comp_P0_S3}, with the corresponding estimation performance in Table \ref{tab_P0_Est_perf} (bold entries indicate the minimum among the surrogate objectives). Since Gramian-based and the infinite-horizon covariance-based surrogates are independent of $P_{0|0}$, their optimal configurations remain unchanged across all scenarios and are therefore omitted from Figures \ref{fig_comp_P0_S2} and \ref{fig_comp_P0_S3}. The time required by the brute-force algorithm to solve the objectives in Scenario 1 is shown in Figure \ref{fig_comp_P0_S1_time}. It indicates that computing the infinite-horizon covariance is computationally expensive, whereas the $\log\det$ surrogate is relatively inexpensive.


From this sensitivity analysis, we can observe how the $\mathcal{E}$-optimal location $C^*_\mathcal{E}$ varies through the scenarios. When $\mathrm{diag}(P_{0|0}(\Xi\setminus \partial\Xi_{u_{\mathrm{Act}}}))> 0.004$ (Scenario 1, Fig.\ \ref{fig_comp_P0_S1}), it seems that the initial covariance dominates the disturbance covariance $Q$ as $C^*_\mathcal{E}$ is located between the heat disturbances and on the opposite side of the more intense actuators (left and front). It seems that it is close to the low-intensity actuators, probably because their effect can only be observed when the sensor is positioned closely. When $\mathrm{diag}(P_{0|0}(\Xi\setminus \partial\Xi_{u_{\mathrm{Act}}}))< 0.0001$ (Scenario 2, Fig.\ \ref{fig_comp_P0_S2}), the initial covariance seems dominated by the UV exposure disturbance as $C^*_\mathcal{E}$ is on the exposure area. Finally, when $P_{0|0}$ is large only at one actuator (Scenario 3, Fig.\ \ref{fig_comp_P0_S3}), $C^*_\mathcal{E}$ is located on that actuator.

\begin{table}[t]
\centering
\caption{Parameter values of the scenarios - Sensitivity to $P_{0|0}$.}
\begin{tabular}{l|l}
Parameter & $P_{0|0}\ [\mathrm{K}^2]$ \\ \hline
Scenario 1& $ P_{0|0}=\mathrm{diag}(0.004), \xi\in\{\Xi\setminus \partial\Xi_{u_{\mathrm{Act}}}\}$ \\
Scenario 2 & $P_{0|0}=\mathrm{diag}(0.0001), \xi\in\{\Xi\setminus \partial\Xi_{u_{\mathrm{Act}}}\}$  \\
Scenario 3 & $P_{0|0}=\mathrm{diag}(0.004), \xi\in\{\partial\Xi_{u_{\mathrm{ActBack}}}\}$ 
\end{tabular}
\label{tab_val_sc_P0}
\end{table}
\begin{table}[t]
\centering
\caption{Estimation performance of the sensor locations defined in Table \ref{tab_sum_costs}, for different scenarios - Sensitivity to $P_{0|0}$.}
\label{tab_P0_Est_perf}
\begin{tabular}{l|lll}
 Sensor & \multicolumn{3}{c}{$\mathcal{E}(C)$ $[\mathrm{nm}^2]$ }\\
 Location &Scenario 1& Scenario 2 & Scenario 3 \\ \hline
 $C^*_{\mathcal{E}}$ & $8581.0$ & $278.5$ & $124.8$ \\\hline
  $C^*_{P_{\infty}}$ & $8667.5$ & $\bm{279.4}$ & $1976.4$\\
 $C^*_{ld}$ & $8885.2$ & $334.3$ & $2050.3$\\
 $C^*_{\mathcal{W}_{k_f}}$ & $8657.9$ & $344.5$ & $2050.3$\\
 $C^*_{\mathcal{W}_{\infty}}$ & $\bm{8643.1}$ & $348.8$ & $\bm{427.3}$
\end{tabular} 
\end{table}
None of the surrogate objectives has a similar behavior as $C^*_\mathcal{E}$, or gives a close estimation performance to that of $C^*_\mathcal{E}$. The Gramian- and infinite-horizon covariance-based surrogates, being independent of $P_{0|0}$, show different estimation performances, ranging from close to substantially worse than that of $C^*_\mathcal{E}$, making those surrogates unreliable. Nevertheless, a more nuanced discussion is necessary for the infinite-horizon covariance-based surrogate. Its optimal location, on the UV exposure on the side of the most intense actuators, suggests that, in the long term, the dominant heat disturbance originates from the UV exposure. In terms of estimation performance, this surrogate yields low estimation accuracy when the initial covariance is dominant (Scenario 1 and 3), but improves when $P_{0|0}$ is dominated (Scenario 2). If $P_{0|0}$ matches the steady-state covariance, $C^*_{P_{\infty}}$ and $C^*_\mathcal{E}$ are expected to coincide, as the finite- and infinite-horizon problems \eqref{eq_IF_Cov_tr} and \eqref{eq_FH_Cov_tr} become equivalent. 

For the $\log\det$ surrogate, its optimal sensor location $C^*_{ld}$ is positioned at the main actuator disturbance (left actuator), and remains unchanged when varying $P_{0|0}$. Even increasing the diagonal entries of $P_{0|0}$ up to $10^4$ does not have an impact. Also, observe that $Q = \mathrm{diag}([0.05,\ 0.0001, 1, 0.64, 0.36, 0.16])\cdot 10^6$ where the maximum value corresponds to the left actuator. It seems that this metric places the sensor directly at the disturbance with the highest variance to remove directly the uncertainty entering at those nodes. 


\subsubsection[Sensitivity to Q]{Sensitivity to the disturbance covariance $Q$}
We investigate the sensitivity of the surrogate objectives for different heat disturbance covariance matrices presented in Table \ref{tab_val_sc_Q} while removing the effect of the initial covariance matrix, i.e., $P_{0|0} = 10^{-16}$. The first scenario has no UV disturbance.  In Scenario 2 and 3, the standard deviation of the UV disturbance is increased to $3\, \mathrm{W}$ and $5\,\mathrm{W}$. In the fourth scenario, the standard deviation of the back actuator disturbance is increased from $2$ to $6\,\mathrm{W}$. The first three scenarios show the effect of increasing the variance of one disturbance, while the last one illustrates the effect of two strong disturbances. 

\begin{figure}[t]
    \centering
    \includegraphics[width = \columnwidth]{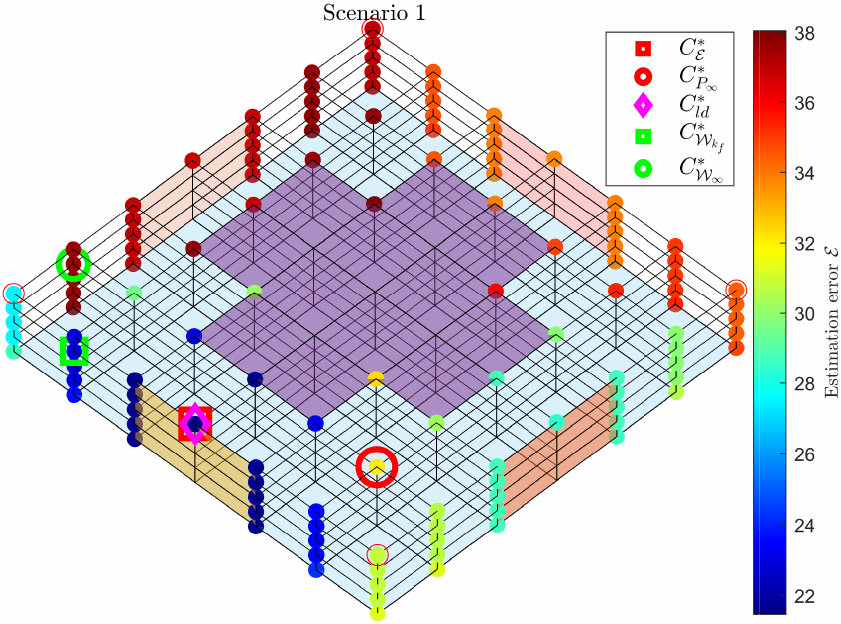}
    \caption{Optimal sensor locations - Sensitivity to $Q$: Scenario 1}
    \label{fig_comp_Q_S1}
\end{figure}

\begin{figure}[t]
    \centering
    \includegraphics[width = \columnwidth]{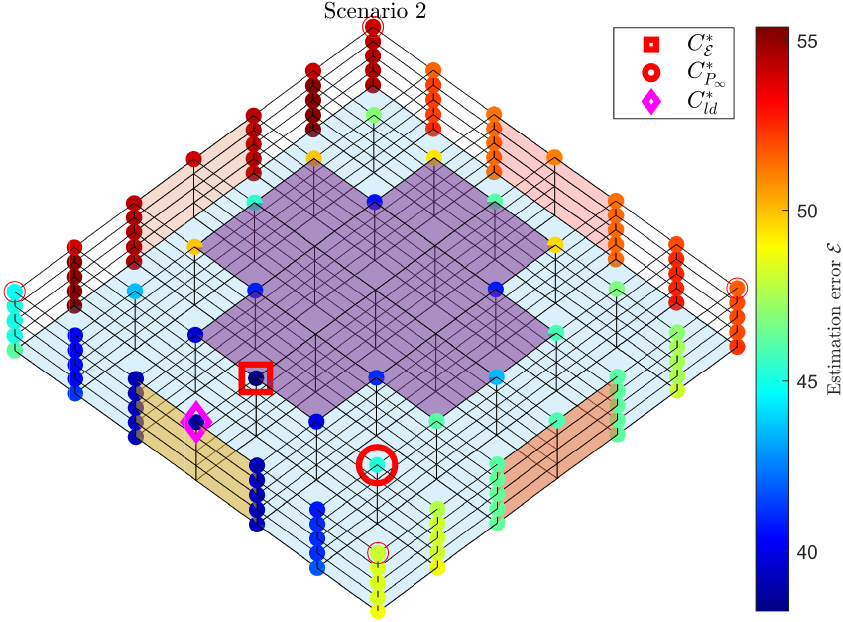}
    \caption{Optimal sensor locations - Sensitivity to $Q$: Scenario 2}
    \label{fig_comp_Q_S2}
\end{figure}

\begin{figure}[t]
    \centering
    \includegraphics[width = \columnwidth]{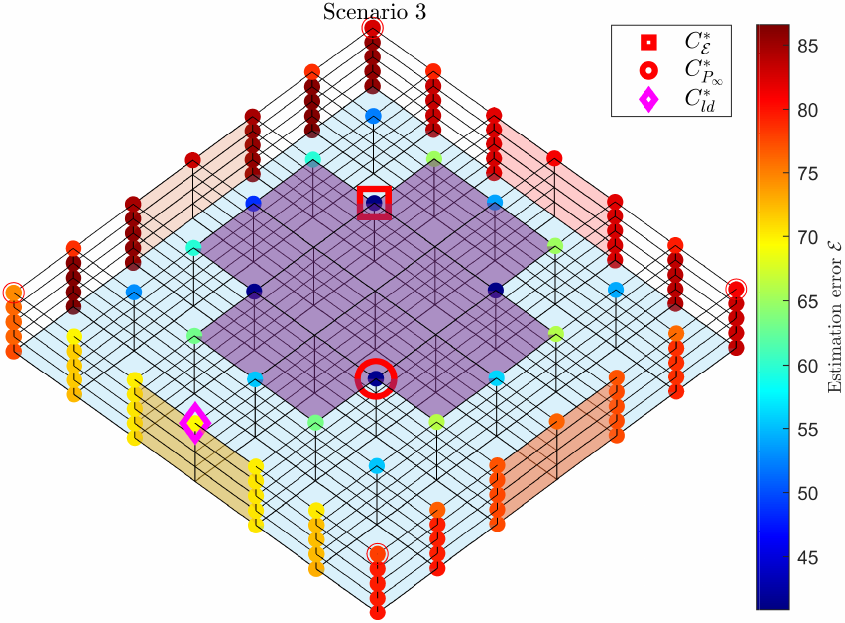}
    \caption{Optimal sensor locations - Sensitivity to $Q$:
    Scenario 3}
    \label{fig_comp_Q_S3}
\end{figure}

\begin{figure}[t]
    \centering
    \includegraphics[width = \columnwidth]{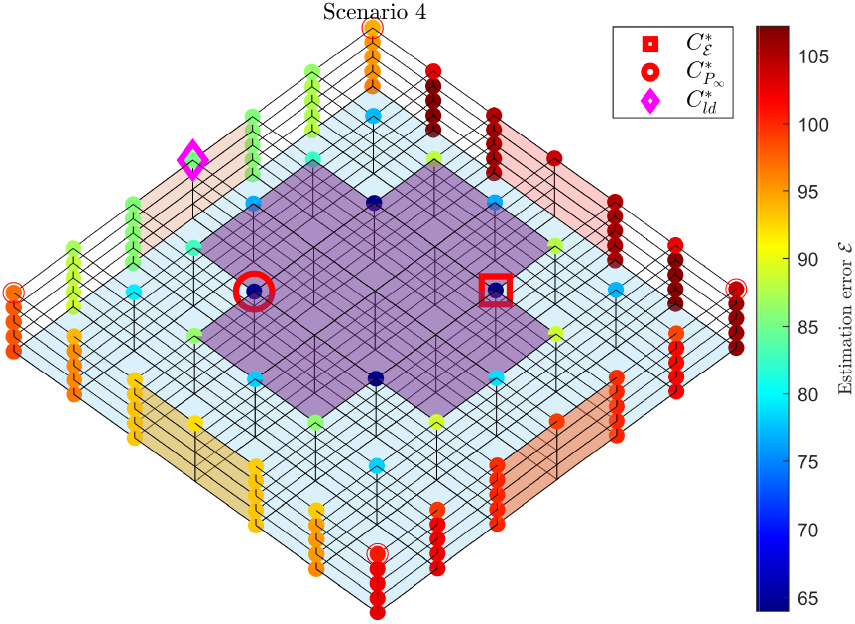}
    \caption{Optimal sensor locations - Sensitivity to $Q$: Scenario 4}
    \label{fig_comp_Q_S4}
\end{figure}

For each scenario, the optimal sensor locations of each surrogate objective are shown in Figures \ref{fig_comp_Q_S1} -- \ref{fig_comp_Q_S4}, with the corresponding estimation performance in Table \ref{tab_Q_Est_perf}. Since the Gramian-based surrogates are independent of $Q$, their optimal sensor locations remain unchanged across all scenarios and are therefore omitted from Figures \ref{fig_comp_Q_S2} -- \ref{fig_comp_Q_S4}. When the standard deviation of the UV disturbance in Scenario 3 is $\gtrsim 13\, \mathrm{W}$, $C^*_{ld}$ moves to the same location of $C^*_{P_{\infty}}$.

Although none of the surrogate objectives matches the estimation performance of $C^*_{\mathcal{E}}$ for varying $Q$, this sensitivity analysis shows that the $\log\det$-objective can give a close configuration to $C^*_{\mathcal{E}}$, under certain conditions. With no exposure load (Scenario 1, Fig.\ \ref{fig_comp_Q_S1}), both $C^*_{\mathcal{E}}$ and $C^*_{ld}$ lie at the dominant actuator while the location of the infinite-horizon one remains between the two main actuators. As the exposure disturbance increases (Scenario 2 and 3, Fig.\ \ref{fig_comp_Q_S2} and \ref{fig_comp_Q_S3}), $C^*_{\mathcal{E}}$ shifts to the exposure whereas $C^*_{ld}$ remains unchanged. The $\log\det$-optimal location requires higher UV disturbance intensity to move to the exposure load. The $\log\det$-objective is most appropriate when only one disturbance dominates. As noted in Remark \ref{rmk_logdetVStracce}, the $\log\det$-objective measures the volume of the estimation error ellipsoid. Therefore, minimizing this criterion tends to reduce uncertainty only along the dominant direction, leading to placing the sensor at the most significant disturbance.

\begin{table}[t]
\centering
\caption{Parameter values of the scenarios - Sensitivity to $Q$.}
\begin{tabular}{l|l}
Parameter & $Q\ [(\mathrm{W/m}^2)^2]$ \\ \hline
Scenario 1 & $\mathrm{diag}(([10^{-16},1,5,4,3,2]/\mathrm{u_{Area}})^2)$ \\
Scenario 2 & $\mathrm{diag}(([3,1,5,4,3,2]/\mathrm{u_{Area}})^2)$ \\
Scenario 3 & $\mathrm{diag}(([5,1,5,4,3,2]/\mathrm{u_{Area}})^2)$\\
Scenario 4 & $\mathrm{diag}(([5,1,5,4,3,6]/\mathrm{u_{Area}})^2)$\\
\end{tabular}
\label{tab_val_sc_Q}
\end{table}
\begin{table}[t]
\centering
\caption{Estimation performance of the sensor locations defined in Table \ref{tab_sum_costs}, for the different scenarios - Sensitivity to $Q$.}
\begin{tabular}{l|llll}
 Sensor & \multicolumn{4}{c}{$\mathcal{E}(C)$ $[\mathrm{nm}^2]$ }\\
 Location & Scenario 1 & Scenario 2 & Scenario 3  & Scenario 4\\ \hline
 $C^*_{\mathcal{E}}$ & $21.4$ & $38.2$ & $40.9$ &$63.9$\\ \hline
 $C^*_{P_{\infty}}$ & $32.0$ & $45.2$ & $\bm{41.6}$ & $\bm{64.5}$\\
 $C^*_{ld}$ & $\bm{21.4}$ & $\bm{38.8}$ & $69.5$ &$85.2$\\
 $C^*_{\mathcal{W}_{k_f}}$ & $22.9$ & $40.4$ & $71.6$ &$95.8$\\
 $C^*_{\mathcal{W}_{\infty}}$ & $37.6$ & $55.1$ & $86.1$ &$88.3$
\end{tabular}
\label{tab_Q_Est_perf}
\end{table}

As in the $P_{0|0}$ sensitivity analysis, the Gramian-based criteria yield poor estimation performance $\mathcal{E}$ as they ignore $Q$. In general, they yield lower estimation performance than the covariance-based objectives that include $Q$, see Table \ref{tab_Q_Est_perf}.

Moreover, as the infinite-horizon covariance-based objective depends on $Q$, $C^*_{P_{\infty}}$ gives close estimation performance to that of $C^*_{\mathcal{E}}$ when the initial covariance is dominated by the disturbance covariance (Scenario 1 and 2).



\subsubsection[Sensitivity to Bw]{Sensitivity to the disturbance location $B_w$}
\begin{figure}[t]
    \centering
    \includegraphics[width = \columnwidth]{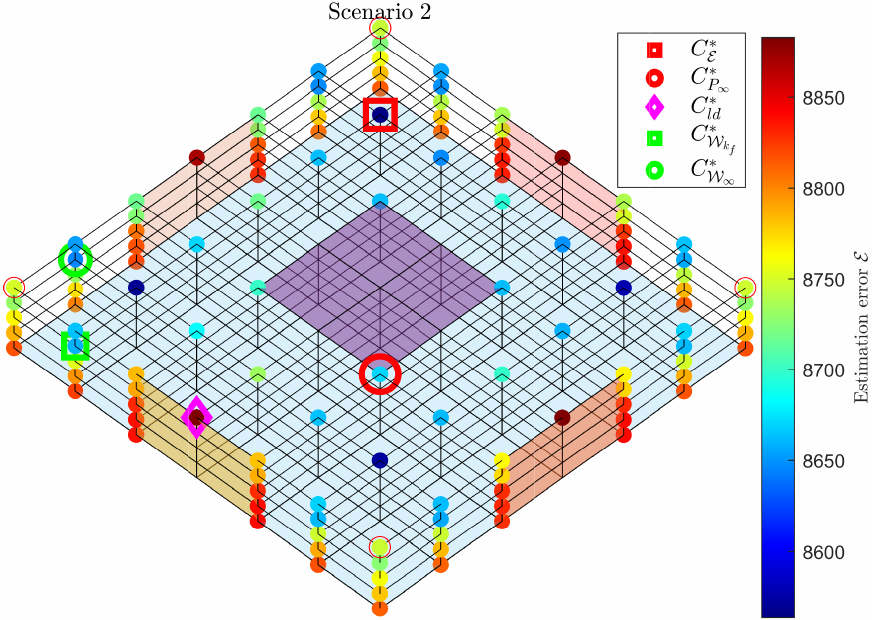}
    \caption{Optimal sensor locations - Sensitivity to $B_w$: Scenario 2}
    \label{fig_comp_B_S2}
\end{figure}

\begin{figure}[t]
    \centering
    \includegraphics[width = \columnwidth]{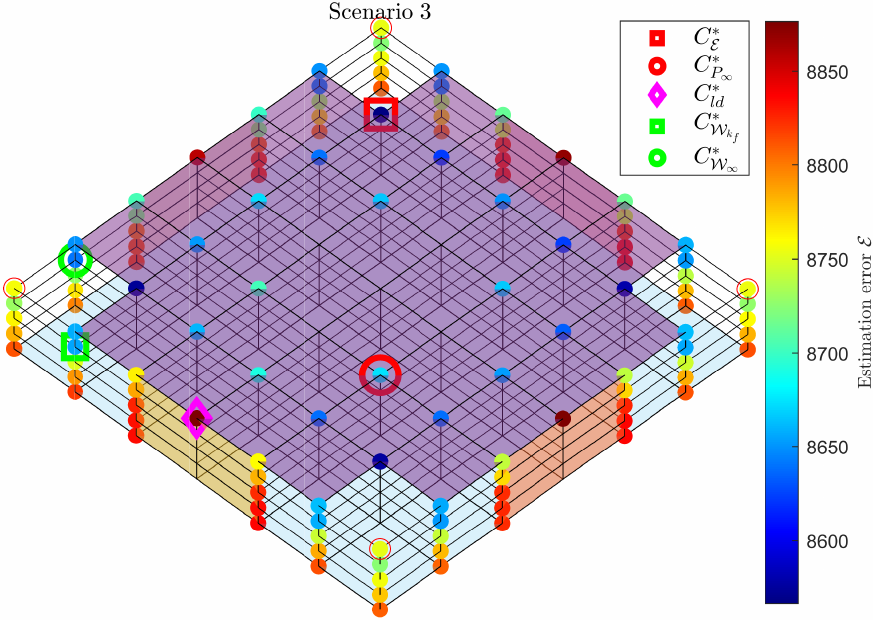}
    \caption{Optimal sensor locations - Sensitivity to $B_w$: Scenario 3}
    \label{fig_comp_B_S3}
\end{figure}

Another factor affecting the estimation performance is the disturbance application area $B_w$. Using the parameter setting of the scenario from Figure \ref{fig_comp_P0_S1} and comparing with Figures \ref{fig_comp_B_S2} and \ref{fig_comp_B_S3} where the UV load diameter is increased and decreased by one element, we observe that changing the exposure area does not affect the sensor locations obtained by the surrogates.



\subsection{Discussion}

In addition to the discussion in Section \ref{sec_compTime_outObs_VS_KF} on the functional observer, we summarize here the key observations on the surrogate objectives.
\begin{itemize}
    \item The Gramian-based objectives have a few advantages: they are computationally cheap (Figure \ref{fig_comp_P0_S1_time}), and their modularity enables the greedy algorithm to be optimal. However, since those objectives are independent of $P_{0|0}$, $Q$ and $B_w$, their corresponding sensor locations are unchanged in the conducted sensitivity analyses, and therefore yield low estimation performance compared to the other surrogate objectives that incorporate those matrices (see Tables \ref{tab_P0_Est_perf} and \ref{tab_Q_Est_perf}).
    \item The infinite-horizon covariance-based criterion is computationally expensive (Figure \ref{fig_comp_P0_S1_time}) and gives only good estimation accuracy when the initial covariance matrix is dominated by the disturbance covariance (See Scenario 2 in Table \ref{tab_P0_Est_perf}, Scenarios 3 and 4 in Table \ref{tab_Q_Est_perf}).
    \item The $\log\det$-objective is a good alternative only when one of the disturbances is dominant (see Scenarios 1 and 2 in Table \ref{tab_Q_Est_perf}). As explained in Remark \ref{rmk_logdetVStracce}, minimizing this criterion tends to reduce uncertainty only along the dominant direction, leading to placing the sensor at the most significant disturbance. This corresponds to the engineering insight of putting a sensor at the location of the dominant disturbance. Its computational cost is low compared to other metrics, but increases with the estimation horizon considered (Figure \ref{fig_comp_P0_S1_time}). Its supermodularity enables the greedy algorithm to find a close configuration to its global optimum, which can be useful when a brute-force approach becomes computationally infeasible.
    \item The location $C^*_{\mathcal{E}}$ seems to capture a trade-off between the initial covariance $P_{0|0}$ and the disturbance covariance $Q$. When the two are "balanced", $C^*_{\mathcal{E}}$ is between the heat loads on the opposite side of the main actuators.
    \item Variations in the UV heat disturbance area have no impact on the optimal sensor locations of the objectives. This is valuable as the exact areas may be unknown. Then, only an approximate surface of application of the disturbances is sufficient for optimal sensor placement.  
\end{itemize}

\section{CONCLUSIONS AND FUTURE WORK}\label{sec_conc}

This paper focuses on the co-design problem of sensor layout and observer for maximizing the short-term output estimation performance of stable discrete LTI stochastic models. In the context of high-precision lithography technology, an alternative observer to the Kalman filter is proposed and different surrogate sensor placement objectives are compared.

The first contribution of this work is the functional observer that is computationally faster than the conventional Kalman filter for 1) relatively small number of time steps and 2) small numbers of sensors, disturbances and outputs compared to the number of states. These conditions are particularly relevant in lithography technologies as those applications fulfill those requirements. One limitation of the functional observer is its high memory usage for gain computation.

The second contribution is the comparison of surrogate sensor placement objectives. For achieving good short-horizon estimation performance, we recommend avoiding Gramian-based objectives even if they are computationally cheap. The infinite-horizon covariance-based objective is a good alternative when the initial covariance is dominated by the disturbances, but it is computationally expensive. The supermodular $\log\det$ surrogate is primarily relevant when one disturbance is dominant, but loses closeness to the true optimum location for multiple dominant disturbances. An important last observation is the invariance of the optimal sensor configurations to variations in the disturbance regions. This indicates that only approximate knowledge of those areas is required for optimal sensor placement. 

Overall, this paper presents approaches to observer and sensor placement design that address computational challenges in high-precision lithography technologies. The proposed strategies are illustrated on an industrial case study of a wafer stage in lithography machines for semiconductor manufacturing. 

Future work will focus on algorithmic strategies to address the sensor placement problem for stable discrete LTI stochastic models, known to be NP-hard and computationally demanding. Besides brute-force and greedy approaches, other methods such as metaheuristic algorithms or convexification techniques will be investigated to identify the most effective strategy. Later, the class of system will be extended by incorporating nonlinear dynamics or by relaxing white-noise assumptions.

\section*{ACKNOWLEDGMENT}
This research is part of the project ThermOpt D$\&$C that  is co-financed by Holland High Tech, top sector High-Tech Systems and Materials, with a PPP innovation subsidy for public-private partnerships for research and development.

\bibliographystyle{ieeetr} 
\bibliography{biblio} 

\appendices
\section{Proof of Theorem \ref{th_OutObs_Off}}\label{ssec_AppTh1}
To derive the optimal gains $\alpha$, a first lemma is stated.
\begin{lemma}\label{Lemma_min_LT}
    Consider a (block) lower triangular matrix $X$. Then,
    \begin{equation*}
        \tr[(X-\Omega)(X-\Omega)^\top]
    \end{equation*}
    is minimal for any matrix $\Omega$ of same size when $X$ equals the (block) lower triangular part of $\Omega$, $X = \mathfrak{L}(\Omega)$, with $\mathfrak{L}$  the operator that selects the lower (block) triangular part of $\Omega$.
\end{lemma}
\begin{proof}
    For a $2\times 2$-blocks matrix $X$,  the matrix $\Omega$ is partitioned conformably,
    \begin{equation*}
        X = \begin{bmatrix}
            X_{11} & 0\\
            X_{21} & X_{22}
        \end{bmatrix},\
        \Omega = \begin{bmatrix}
            \Omega_{11} & \Omega_{12}\\
            \Omega_{21} & \Omega_{22}
        \end{bmatrix}.
    \end{equation*}
    Since the multiplication of a block matrix with its transpose always exists, the trace is $\tr[(X_{11}-\Omega_{11})(X_{11}-\Omega_{11})^\top + \Omega_{12}\Omega_{12}^\top] + \tr[(X_{21}-\Omega_{21})(X_{21}-\Omega_{21})^\top + (X_{22}-\Omega_{22})(X_{22}-\Omega_{22})^\top]$ which is minimum when $X_{11}=\Omega_{11}, X_{21}=\Omega_{21}$ and $X_{22}=\Omega_{22}$, in other words when $X$ equals the (block) lower triangular parts of $\Omega$. The generalization for any order follows the same reasoning.
\end{proof}
Now, Theorem \ref{th_OutObs_Off} can be proved. Using the lifted forms \eqref{eq_out_est_mf_zwv}, \eqref{eq_sys_stocha_out_est_dyn_mf}, the objective function \eqref{eq_out_est_cost_mf} is developed further,
\begin{gather*}
    \E[\|\underline{z}-\hat{\underline{z}}\|^2] = \E[(\underline{z}-\hat{\underline{z}})^\top(\underline{z}-\hat{\underline{z}})]\\
    =\E[(M_{C_z}\underline{x}_{w} - \alpha M_C\underline{x}_{w} - \alpha \underline{v})^\top(M_{C_z}\underline{x}_{w} - \alpha M_C\underline{x}_{w} - \alpha \underline{v})].
\end{gather*}
Since the noises and initial condition are independent, see \eqref{eq_as_ind}, and using the cyclic property of the trace, we have
\begin{align*}
    &\E[\|\underline{z}-\hat{\underline{z}}\|^2]= \tr[\E[\underline{x}_{w}^\top (M_{C_z} - \alpha M_C)^\top(M_{C_z} - \alpha M_C)\underline{x}_{w}]\\
    &\hspace{3cm} + \E[\underline{v}^\top \alpha^\top \alpha \underline{v}]]\\
    &\qquad= \tr[(M_{C_z} - \alpha M_C)P_Q(M_{C_z} - \alpha M_C)^\top + \alpha R_R \alpha^\top]\\
    &\qquad= \tr[M_{C_z} P_Q M_{C_z}^\top + \alpha M_CP_QM_C^\top \alpha^\top - \alpha M_CP_QM_{C_z}^\top\\
    &\hspace{3cm} - M_{C_z} P_QM_C^\top \alpha^\top +\alpha R_R \alpha^\top]\\
    &\qquad= \tr[M_{C_z} P_Q M_{C_z}^\top + \alpha (M_CP_QM_C^\top + R_R) \alpha^\top\\
    &\hspace{3cm} - \alpha M_CP_QM_{C_z}^\top - M_{C_z} P_QM_C^\top \alpha^\top ]
\end{align*}
Finally, denoting $S = M_CP_QM_C^\top + R_R$ and using the completion of the square, we have
\begin{align}
    &\E[\|\underline{z}-\hat{\underline{z}}\|^2]=\tr[M_{C_z} P_Q M_{C_z}^\top + \alpha (M_CP_QM_C^\top + R_R) \alpha^\top\nonumber\\
    &\hspace{3cm} - \alpha M_CP_QM_{C_z}^\top - M_{C_z} P_QM_C^\top \alpha^\top ]\nonumber\\
    &\qquad= \tr[(\alpha - M_{C_z} P_QM_C^\top S^{-1})S(\cdot)^\top + M_{C_z} P_Q M_{C_z}^\top\nonumber\\
    &\hspace{3cm} - M_{C_z}P_QM_C^\top S^{-1} M_C P_Q M_{C_z}^\top].\label{eq_out_est_cost_dev}
\end{align}
This cost is minimal when $\alpha$ minimizes the first term of \eqref{eq_out_est_cost_dev} as it is the only term depending on $\alpha$. Since $S$ is positive-definite, its (block) Cholesky decomposition exists and is given by $S =S_L S_L^\top $ where $S_L$ is a lower (block) triangular matrix. It also follows that $S^{-1} =S_L^{-1^\top} S_L^{-1}$. Then,\eqref{eq_out_est_cost_dev} becomes
\begin{align}
    &\E[\|\underline{z}-\hat{\underline{z}}\|^2]= \tr[(\alpha S_L - M_{C_z} P_QM_C^\top S_L^{-1^\top})(\cdot)^\top\nonumber\\
    & \hspace{2cm}+ M_{C_z} P_Q M_{C_z}^\top\nonumber\\
    &\hspace{2cm} - M_{C_z}P_QM_C^\top S^{-1} M_C P_Q M_{C_z}^\top].\label{eq_out_obs_min_term}
\end{align}
In \eqref{eq_out_obs_min_term}, $\alpha S_L$ is (block) lower triangular whereas $M_{C_z} P_QM_C^\top S_L^{-1^\top}$ is not. Using Lemma \ref{Lemma_min_LT} with $X = \alpha S_L$ and $\Omega = M_{C_z} P_QM_C^\top S_L^{-1^\top}$, and the fact that the lower (block) triangular structure is invariant through inversion, \eqref{eq_out_obs_min_term} is minimized over $\alpha$ when
\begin{align*}
    \alpha S_L &= \mathfrak{L}(M_{C_z} P_QM_C^\top S_L^{-1^\top})\\
    \alpha &= \mathfrak{L}(M_{C_z} P_QM_C^\top S_L^{-1^\top})S_L^{-1}.
\end{align*}

\section{Proof of Theorem \ref{th_OutObs_Onl}}\label{ssec_AppTh2}
To prove the Theorem \ref{th_OutObs_Onl}, we first introduce two lemmas.
\begin{lemma}\label{Lemma_chol_update}
    Let $X\succ 0$ be a symmetric matrix with (block) lower triangular Cholesky factor $L$, $X = LL^\top$. If $L$ is invertible, then the augmented matrix
    \begin{equation*}
        \tilde{X} = \begin{bmatrix}
            X & X_{12}\\
            X_{12}^\top & X_{22}
        \end{bmatrix}
    \end{equation*}
    has a Cholesky decomposition
    \begin{equation*}
        \tilde{X} = \tilde{L}\tilde{L}^\top, \ \tilde{L} = \begin{bmatrix}
            L & 0\\
            X_{12}^\top L^{-\top}  & \mathfrak{L}(X_{22} - X_{12}^\top L^{-\top} L^{-1} X_{12})
        \end{bmatrix}.
    \end{equation*}
\end{lemma}
\begin{proof}
    Computing $\tilde{X}$ using the candidate $\tilde{L}$ gives
    \begin{align*}
        \tilde{X} &= \tilde{L}\tilde{L}^\top\\
        &= \begin{bmatrix}
            L & 0\\
            X_{12}^\top L^{-\top}  & \mathfrak{L}(X_{22} - X_{12}^\top L^{-\top} L^{-1} X_{12})
        \end{bmatrix}\tilde{L}^\top\\
        &= \begin{bmatrix}
            L L^\top & L L^{-1}X_{12}\\
            X_{12}^\top L^{-\top} L^\top & X_{22} 
        \end{bmatrix}= \begin{bmatrix}
            X & X_{12}\\
            X_{12}^\top & X_{22}
        \end{bmatrix}.\qedhere
    \end{align*}
\end{proof}
\begin{lemma}\label{Lemma_inv_LT}
    For a square (block) lower triangular matrix
    \begin{equation*}
        X = \begin{bmatrix}
            X_{11} & 0\\
            X_{21} & X_{22}
        \end{bmatrix},
    \end{equation*}
    with square matrices $X_{11}$ and $X_{22}$ invertible. The inverse is
    \begin{equation*}
        X^{-1} = \begin{bmatrix}
            X_{11}^{-1} & 0\\
            -X_{22}^{-1}X_{21} X_{11}^{-1} & X_{22}^{-1}\\
        \end{bmatrix}.
    \end{equation*}
\end{lemma}
\begin{proof}
    This follows directly from verifying $XX^{-1}=I$ and $X^{-1}X=I$.
\end{proof}

To prove Theorem \ref{th_OutObs_Onl}, note that $S^+$ in \eqref{eq_out_est_SLplus} extends $S$ by one row and column. Its Cholesky factor is given by Lemma \ref{Lemma_chol_update}, and its inverse is obtained by Lemma \ref{Lemma_inv_LT},
\begin{align}\label{eq_SLplus}
    S_L^+ &= \begin{bmatrix}
        S_L & 0\\
        S_{12}^{+^\top} S_L^{-\top} & \mathfrak{L}(S_{22}^+ - S_{12}^{+^\top}S^{-1} S_{12}^{+})
    \end{bmatrix}\\
    S_L^{+^{-1}} &= \begin{bmatrix}
        S_L^{-1} & 0\\
        -(S_{L}^{+^{-1}})_{22}^{-1} S_{12}^{+^\top} S^{-1} & (S_{L}^{+^{-1}})_{22}
    \end{bmatrix}\\
    &=\begin{bmatrix}
        S_L^{-1} & 0\\
        (S_{L}^{+^{-1}})_{21} & (S_{L}^{+^{-1}})_{22}
    \end{bmatrix},\label{eq_SLplusInv}
\end{align}
where
\begin{equation*}
    (S_{L}^{+^{-1}})_{22} = \mathfrak{L}(S_{22}^+ - S_{12}^{+^\top}S^{-1} S_{12}^{+})^{-1}.
\end{equation*}
Now, we have all the elements to compute $\alpha^+$. Substituting \eqref{eq_PQplus_Rplus}, \eqref{eq_MCzplus}, \eqref{eq_MCplus}, \eqref{eq_SLplusInv} in \eqref{eq_out_est_a}, we obtain
\begin{align*}
    &\alpha^+ = \mathfrak{L}\left(M_{C_z}^+ P_Q^+M_C^{+^\top} S_L^{+^{-\top}}\right)S_L^{+^{-1}}\\
    &=\mathfrak{L}\left(\begin{bmatrix}
        M_{C_z} &0\\
        M_{C_{z_{end,1:k}}}^+ & C_zB\\
    \end{bmatrix}\begin{bmatrix}
        P_Q & 0\\
        0 & Q
    \end{bmatrix}\begin{bmatrix}
        M_C^\top &M_{C_{end,1:k}}^{+^\top}\\
        0 & B^\top C^\top\\
    \end{bmatrix}\right.\nonumber\\
    &\qquad\left.\begin{bmatrix}
        S_L^{-\top} & (S_{L}^{+^{-1}})_{21}^\top\\
        0 & (S_{L}^{+^{-1}})_{22}^\top
    \end{bmatrix}\right)
    \begin{bmatrix}
        S_L^{-1} & 0\\
        (S_{L}^{+^{-1}})_{21} & (S_{L}^{+^{-1}})_{22}
    \end{bmatrix}\\
    &= \begin{bmatrix}
        \alpha_{1:k,1:k} & 0\\
        \alpha_{k+1,1:k} & \alpha_{k+1,k+1}
    \end{bmatrix}
\end{align*}
with $\alpha_{1:k,1:k}, \alpha_{k+1,1:k}, \alpha_{k+1,k+1}$ defined as in \eqref{eq_out_est_a}, \eqref{eq_out_obs_k1_1} and \eqref{eq_out_obs_k1_2}, respectively.

\section{Modularity, greedy algorithm and optimality bound} \label{ssec_AppMod}
The modularity definitions and properties, as well as the optimality bound of the greedy algorithm are recalled below.
\begin{definition}[Submodularity and Supermodularity]
    A set function $f: 2^V \mapsto \mathbb{R}$, where $2^V$ denotes the power set (i.e., subsets) of $V$, is submodular (supermodular) if $\forall\,A\subseteq B\subseteq V$, and $\forall s\in V\setminus B$, 
    \begin{equation}
        f(A\cup \{s\}) - f(A) \underset{(\leq)}{\geq} f(B\cup\{s\}) - f(B).
    \end{equation}
\end{definition} 
\begin{definition}[Modularity] 
    A set function $f: 2^V \mapsto \mathbb{R}$ is modular if it is both sub- and supermodular.
\end{definition}
\begin{theorem}[Modularity \cite{lovaszSubmodularFunctionsConvexity1983}]\label{th_mod}
    A set function $f: 2^V \mapsto \mathbb{R}$ is modular if and only if for any subset $S\subseteq V$, 
    \begin{equation}
        f(S) = w(\emptyset) +\sum_{s\in S} w(s)
    \end{equation}
    for some weight function $w:V\mapsto\mathbb{R}$ and the empty set $\emptyset$.
\end{theorem}
\begin{definition}[Nondecreasing and nonincreasing]
    A set function $f: 2^V \mapsto \mathbb{R}$ is nondecreasing (nonincreasing) if $\forall\,A\subseteq V$, and $\forall s\in V\setminus A$, 
    \begin{equation}
        f(A\cup \{s\}) \underset{(\leq)}{\geq} f(A).
    \end{equation}
\end{definition}

Consider the problem of selecting a subset of $V$ of size $K$ that maximizes a cost $f$. If $f$ is modular, the global optimum is directly obtained by selecting the $K$ elements with the highest individual contribution to the cost (which follows from Theorem \ref{th_mod}). If $f$ is submodular, the problem is NP-hard \cite{nemhauserAnalysisApproximationsMaximizing1978}, but the greedy algorithm Algo.\ \ref{algo_Greedy} finds a near-optimal solution with closeness guarantees, as stated in the next theorem. The algorithm finds the subset $S_{G}\subseteq V$ by iteratively adding the element that maximizes $f$ until it contains $K$ elements. The optimization problem at Line \ref{alg_greedy_line_min} of Algo.\ \ref{algo_Greedy} is solved by an exhaustive search.

\begin{algorithm}[b]
    \caption{Greedy algorithm for subset selection \cite{nemhauserAnalysisApproximationsMaximizing1978}}
    \label{algo_Greedy}
    \begin{algorithmic}[1] 
        \Init $S_{G} \gets \emptyset, i\gets1, V^i \gets V$ 
        \While{$i \leq K$}
        \State $v^* = \argmax_{v^*\in V^i} f(S_G \cup \{v^*\})$ \label{alg_greedy_line_min}
        \If{$f(S_G \cup \{v^*\}) - f(S_G)\leq0$}
        \State Stop
        \Else
        \Set $S_{G} \gets S_{G} \cup \{v^*\}; V^i \gets V^i\setminus\{v^*\}; i\gets i+1$
        \EndIf
        \EndWhile
        \Output $S_{G}$
    \end{algorithmic}
\end{algorithm}

\begin{theorem}[Optimality bound of the greedy algorithm \cite{nemhauserAnalysisApproximationsMaximizing1978}]\label{th_bound_opt_Greedy}
    The optimality bound of the Greedy Algo. \ref{algo_Greedy} to solve
    \begin{equation}\label{eq_th_opt_bound_prob}
        \max_{S\subseteq V} f(S)\quad \text{subject to}\quad |S|\leq K
    \end{equation}
    where $|S|$ is the cardinality of $S$ and $f \not\equiv 0$ is a submodular nondecreasing function, is given by
    \begin{equation}
        \frac{f^*-f^G}{f^*-f(\emptyset)} \leq \left(\frac{K-1}{K}\right)^K\leq e^{-1}\approx 0.37
    \end{equation}
    with $f^G$ the cost value obtained by the greedy algorithm, and $f^*$ the cost value of the global optimum of \eqref{eq_th_opt_bound_prob}.
\end{theorem}
\begin{remark} \label{rmk_minmax_subsuper}
    Maximizing the submodular function $f$ is equivalent to minimizing the supermodular function $-f$,
    \begin{equation}
        \max_{S\subseteq V} f(S) \Leftrightarrow \min_{S\subseteq V} -f(S).
    \end{equation}
\end{remark}

In some cases, the $\log\det$ is used instead of the trace of a covariance matrix to induce sub- or supermodularity. However, the $\log\det$ is only well-defined for positive definite matrices. Replacing the determinant with the pseudo-determinant can restore the desired modularity property. In particular, as shown in Theorem \ref{Th_logpdet_identity}, if $\log\det(P)$ is sub- or supermodular, then $\log\mathrm{pdet}(MPM^\top)$, retains the same property, since
\begin{equation}
    \log\mathrm{pdet}(MPM^\top) = \log\det(P) + \log\det(M^\top M).
\end{equation}

\begin{theorem}\label{Th_logpdet_identity}
  Consider a symmetric square matrix $P\succ 0$ and a tall matrix $M$ with full column rank. Then we have
  \begin{equation}
    \mathrm{pdet}(MPM^\top) = \det(P) \det(M^\top M)
  \end{equation}
  with $\mathrm{pdet}(\cdot)$ being the pseudo-determinant defined as the product of the nonzero eigenvalues of its argument.
\end{theorem}
\begin{proof}
  The proof relies on the fact that for an $m\times n$ matrix $A$, $m>n$, if $AA^\top$ has rank $m$, and if $A^\top A$ is invertible and has rank $n$, then the nonzero eigenvalues of $AA^\top$ and $A^\top A$ are identical, and thus $\mathrm{pdet}(AA^\top) = \det(A^\top A)$. 

  Denote the symmetric square root matrix $P^{1/2}$ of $P$ such that $P= P^{1/2} P^{1/2}$ and $A = MP^{1/2}$. We have that
  \begin{align}
    \mathrm{pdet}(MPM^\top) 
    &= \det( P^{1/2} M^\top MP^{1/2})\\
    &= \det( P^{1/2}) \det(M^\top M) \det(P^{1/2})\\
    &= \det(P) \det(M^\top M).\qedhere
  \end{align}
\end{proof}

\section{A basic time complexity comparison: functional observer vs\ Kalman filter}\label{sec_out_obs_Complexity}
To compare the time complexity of the conventional Kalman filter with the functional observer, we assume $\mathcal{O}(mnp)$ for multiplying an $m\times n$ matrix by an $n\times p$ matrix. Moreover, we assume that the number of states is (much) larger than the number of disturbances which is larger than the number of measurements and outputs, i.e., $n_z,n_y<n_w\ll n$. The Kalman filter's complexity is dominated by the prediction step involving three $n\times n$ matrix multiplication, giving $\mathcal{O}(n^3)$.

The functional observer, derived in Section \ref{sec_out_obs_der}, is given in Algorithm \ref{algo_out_obs} with \textbf{augTri} an operator augmenting a matrix's row by preserving the lower (block) triangular structure, \textbf{augDiag} an operator augmenting a matrix's diagonal. The complexity analysis of the algorithm is presented in Table \ref{Tab_OutEst_Compl}. Since the previous elements of $M_{C_z}$ can be used to compute $M_{C_{z_{end,1:k}}}^+$ at Line \ref{algo_out_obs_line_MCzplus}, the complexity is $\mathcal{O}(n_zn^2 + n_znn_w) = \mathcal{O}(n_zn^2)$. A similar reasoning is used for Line \ref{algo_out_obs_line_MCplus}. In overall, the complexity of the algorithm at time step $k$ is $\mathcal{O}(n_y(n+kn_w)^2 + n_z(n+kn_w)^2)$. The functional observer is faster than the Kalman filter when the number of measurements, outputs and disturbances are small compared to the state dimension and when small number of time steps is computed ($kn_y$, $kn_z$ and $kn_w$ are small compared to $n$).

\begin{algorithm}[t]
    \caption{Discrete-time functional observer with time-horizon $k_f$}
    \label{algo_out_obs}
    \begin{algorithmic}[1]
        \Input $A, B, C, u_k, y_k, \hat{x}_{0|0}, P_{0|0}, Q, R$ 
        \State $M_{C_z}, M_C, S_L^{-1}, R_R, \alpha \gets [\ ]$
        \State $P_Q \gets P_{0|0}$
        \For{$k = 0, \cdots, k_f-1$}
        \State $M_{C_{z_{end,1:k}}}^+ \gets C_zA^{k+1}|C_zA^{k}B|\cdots|C_zAB$ \label{algo_out_obs_line_MCzplus}
        \Statex \hfill \Comment{$\mathcal{O}(n_z n^2)$}
        \State $M_{C_{end,1:k}}^+ \gets CA^{k+1}|CA^{k}B|\cdots|CAB$  \label{algo_out_obs_line_MCplus}\Comment{$\mathcal{O}(n_y n^2)$}
        \State $S_{12}^+ \gets M_CP_QM_{C_{end,1:k}}^{+^\top}$ \Comment{$\mathcal{O}\left(n_y(n+kn_w)^2\right)$}\label{algo_out_obs_line_SLplus12}
        \State $S_{22}^+ \gets M_{C_{end,1:k}}^{+}P_QM_{C_{end,1:k}}^{+^\top} + CB Q B^\top C^\top + R$ \label{algo_out_obs_line_SLplus22}
        \Statex\hfill \Comment{$\mathcal{O}\left(n_y(n+kn_w)^2\right)$}
        \State $(S_L^{+^{-1}})_{22} \gets \mathfrak{L}(S_{22}^+ - S_{12}^{+^\top}S^{-1}S_{12}^+)^{-1}$\label{algo_out_obs_line_SLplusinv22}
        \Statex \hfill\Comment{$\mathcal{O}\left(n_y(kn_y)^2\right)$} 
        \State $(S_L^{+^{-1}})_{21} \gets -(S_L^{+^{-1}})_{22} S_{12}^{+^\top} S^{-1}$ \Comment{$\mathcal{O}\left(n_y(kn_y)^2\right)$}\label{algo_out_obs_line_SLplusinv21}
        \State $\alpha_{k+1,1:k} \gets $ as Equation \eqref{eq_out_obs_k1_1} \Comment{$\mathcal{O}\left(n_z(n + kn_w)^2\right)$}\label{algo_out_obs_line_a1k}
        \State $\alpha_{k+1,k+1} \gets $ as Equation \eqref{eq_out_obs_k1_2} \Comment{$\mathcal{O}\left(n_z(n + kn_w)^2\right)$}\label{algo_out_obs_line_ak1}
        \State $\hat{z}_{k+1|k+1} \gets  \sum_{l=1}^{k+1} \alpha_{k+1,l} y_l$
        \State $M_{C_z} \gets M_{C_z} \augTri M_{C_{z_{end,1:k}}}^+ | C_zB$\label{algo_out_obs_line_MCz}
        \State $M_C \gets M_C \augTri M_{C_{end,1:k}}^+ | CB$\label{algo_out_obs_line_MC}
        \State $P_Q \gets P_Q \augDiag Q$\label{algo_out_obs_line_PQ}
        \State $R_R \gets R_R \augDiag R$\label{algo_out_obs_line_RR}
        \State $S_L^{-1} \gets S_L^{+^{-1}}$\label{algo_out_obs_line_SL}
        \State $\alpha\gets \alpha \augTri \alpha_{k+1,1:k} | \alpha_{k+1,k+1}$
        \EndFor
        \Output $\hat{\underline{z}}, \alpha$
    \end{algorithmic}
\end{algorithm}

\begin{table}[h]
    \centering
        \caption{Complexity analysis of the functional observer.}
    \resizebox{\columnwidth}{!}{%
    \begin{tabular}{llll} 
       Line & (Limiting) &Matrix sizes & Complexity\\
       &Operations&&\\\hline
    \ref{algo_out_obs_line_MCzplus} & $(C_zA^k)A$ & $(n_z\times n), (n\times n)$ & $\mathcal{O}(n_zn^2)$\\
    & $(C_zA^k)B$ & $(n_z\times n), (n\times n_w)$ & $\mathcal{O}(n_zn n_w)$\\ \noalign{\arrayrulewidth=.5mm}\arrayrulecolor{lightgray}\hline
    \ref{algo_out_obs_line_MCplus}& $(CA^k)A$ & $(n_y\times n), (n\times n)$ & $\mathcal{O}(n_yn^2)$\\
    & $(CA^k)B$ & $(n_y\times n), (n\times n_w)$ & $\mathcal{O}(n_yn n_w)$\\\noalign{\arrayrulewidth=.5mm}\arrayrulecolor{lightgray}\hline
    \ref{algo_out_obs_line_SLplus12} & $M_CP_QM_{C_{end,1:k}}^{+^\top}$ & $\begin{aligned}
     &kn_y\times(n+kn_w),\\ & (n+kn_w)\times (n+kn_w),\\ & (n+kn_w)\times n_y
    \end{aligned}$ & $\mathcal{O}(n_y(n+kn_w)^2)$\\\noalign{\arrayrulewidth=.5mm}\arrayrulecolor{lightgray}\hline
    \ref{algo_out_obs_line_SLplus22}&$P_QM_{C_{end,1:k}}^{+^\top}$ & $\begin{aligned}
        &(n+kn_w)\times (n+kn_w),\\ & (n+kn_w)\times n_y
    \end{aligned}$ & $\mathcal{O}(n_y(n+kn_w)^2)$\\\noalign{\arrayrulewidth=.5mm}\arrayrulecolor{lightgray}\hline
    \ref{algo_out_obs_line_SLplusinv22} &$S^{-1}S_{12}^{+}$ & $(kn_y\times kn_k)$, $kn_y\times n_y$ & $\mathcal{O}(n_y(kn_y)^2)$\\
    &$\mathfrak{L}(\cdot)$ & $n_y\times n_y$ & $\mathcal{O}(n_y^3)$\\
    &$(\cdot)^{-1}$ & $n_y\times n_y$ & $\mathcal{O}(n_y^3)$\\\noalign{\arrayrulewidth=.5mm}\arrayrulecolor{lightgray}\hline
    \ref{algo_out_obs_line_SLplusinv21} &$S^{-1}S_{12}^{+}$ & $(kn_y\times kn_k)$, $kn_y\times n_y$ & $\mathcal{O}(n_y(kn_y)^2)$\\\noalign{\arrayrulewidth=.5mm}\arrayrulecolor{lightgray}\hline
    \ref{algo_out_obs_line_a1k}, \ref{algo_out_obs_line_ak1} & $M_{C_{z_{end,1:k}}}^+ P_QM_C^\top$ &$\begin{aligned}
    &n_z\times(n+kn_w),\\ & (n+kn_w)\times (n+kn_w),\\ & (n+kn_w)\times kn_y
    \end{aligned}$ & $\mathcal{O}(n_z(n+kn_w)^2)$\\
    \end{tabular}
    }
    \label{Tab_OutEst_Compl}
\end{table}

\end{document}